\documentclass[11pt]{article}
\usepackage[a4paper,margin=0.9in]{geometry}
\usepackage[english]{babel}
\usepackage{amsmath,amssymb,amsthm,mathtools,microtype}
\usepackage{enumitem,needspace,titlesec}
\usepackage{tikz}
\usetikzlibrary{arrows.meta}
\usepackage[font=small,labelfont=bf,labelsep=period]{caption}
\definecolor{ink}{HTML}{164E68}
\definecolor{accent}{HTML}{A74823}
\tikzset{point/.style={circle,fill=black,inner sep=1.65pt},
         walk/.style={line width=.95pt,draw=ink},
         link/.style={line width=1.05pt,draw=accent,dash pattern=on 3pt off 2pt},
         line cap=round,line join=round}
\titlespacing*{\subsection}
  {0pt}{2.2ex plus .4ex minus .2ex}{1ex plus .2ex}
\setlist{leftmargin=*,topsep=4pt,itemsep=3pt,parsep=0pt}
\counterwithin{figure}{section}
\numberwithin{equation}{section}
\titlespacing*{\section}
  {0pt}{2.5ex plus .5ex minus .2ex}{1.2ex plus .2ex}
\usepackage[hidelinks]{hyperref}
\usepackage[capitalise,noabbrev]{cleveref}
\hypersetup{pdftitle={A Solution to Erd\H{o}s's Problem on Edge-Disjoint Cycles},
pdfauthor={Xiaolin Wang, Guangmiao Yu},
pdfsubject={Extremal graph theory},
pdfkeywords={edge-disjoint cycles, regular subgraphs, Hamilton cycles,
expansion, perfect matchings}}
\newtheorem{theorem}{Theorem}[section]
\newtheorem{lemma}[theorem]{Lemma}
\newtheorem{proposition}[theorem]{Proposition}
\theoremstyle{definition}
\newtheorem{probelms}[theorem]{Problem}
\crefname{probelms}{Problem}{Problems}
\crefname{proposition}{Proposition}{Propositions}
\DeclareMathOperator{\dist}{dist}
\newcommand{\E}{\mathbb{E}}
\newcommand{\energy}{\mathcal{E}}
\crefname{lemma}{Lemma}{Lemmas}
\crefname{theorem}{Theorem}{Theorems}
\newcommand{\head}[1]{\par\smallskip\Needspace{3\baselineskip}\noindent\textbf{#1.}\enspace\ignorespaces}
\DeclareMathOperator{\girth}{girth}
\AtBeginDocument{%
  \setlength{\abovedisplayskip}{7pt plus 2pt minus 2pt}%
  \setlength{\belowdisplayskip}{7pt plus 2pt minus 2pt}%
  \setlength{\abovedisplayshortskip}{4pt plus 2pt}%
  \setlength{\belowdisplayshortskip}{5pt plus 2pt minus 2pt}%
}
\title{A Solution to Erd\H{o}s's Problem on Edge-Disjoint Cycles}
\date{}
\author{
Xiaolin Wang\thanks{Corresponding author. School of Mathematics and
Statistics, Fuzhou University, Fuzhou 350108, P.R. China
\mbox{(Email: xiaolinw92@163.com)}}
\and
Guangmiao Yu\thanks{School of Mathematics and Statistics, Fuzhou
University, Fuzhou 350108, P.R. China
\mbox{(Email: guangmiaoyu@163.com)}}
}
\begin{document}
\let\authornote\thanks
\renewcommand{\thanks}[1]{\authornote{\protect\raggedright #1}}
\maketitle

\begin{abstract}
We prove that, for every $k\ge2$ and all sufficiently large $n$ in
terms of $k$, the number of edges needed to force $k$ pairwise
edge-disjoint cycles with the same vertex set in an $n$-vertex graph
is $\Theta(k^2n\log\log n)$, with absolute implied constants. This
settles a problem of Erd\H{o}s from 1975 and answers a question of
Chakraborti, Janzer, Methuku and Montgomery.
\end{abstract}

\section{Introduction}

In 1975, Erd\H{o}s~\cite[Problem~29]{Erdos} asked how many edges
in an $n$-vertex graph force two edge-disjoint cycles with the same
vertex set. This is \href{https://www.erdosproblems.com/585}{Problem~585}
on the Erd\H{o}s Problems website.

For several related problems, a linear number of edges suffices.
Bollob\'as~\cite{Bollobas} proved this for two nested cycles, and
Chen, Erd\H{o}s and Staton~\cite{CES} extended his result to any
fixed number of nested cycles. For nested cycles without geometric
crossings, Gil Fern\'andez, Kim, Kim and Liu~\cite{FKKL} proved a
linear bound for two cycles, and Ai, Gutin and Hao~\cite{AGH} proved
one for any fixed number of cycles. Gil Fern\'andez and Liu~\cite{GFL}
also obtained a linear bound for pillars, settling a conjecture of
Thomassen.

Requiring the two cycles to have the same vertex set changes the
answer. Indeed, their union is $4$-regular. In 1995, Pyber, R\"odl
and Szemer\'edi~\cite{PRS} constructed $n$-vertex graphs with
$\Omega(n\log\log n)$ edges and no $4$-regular subgraph.

Another related problem concerns cycles with many chords. If two
edge-disjoint cycles have the same vertex set, every edge of one
is a chord of the other. Chen, Erd\H{o}s and Staton~\cite{CES}
studied how many edges force a cycle with at least as many chords
as vertices. Wang~\cite{Wang} and, independently, Kim~\cite{Kim}
determined the order of magnitude for this problem, showing that
even this weaker condition requires a superlinear number of edges.

In this paper, we study Erd\H{o}s's question for any fixed number
of cycles. For an integer $k\ge2$, let $f_k(n)$ be the least integer
$m$ such that every $n$-vertex graph with at least $m$ edges
contains $k$ pairwise edge-disjoint cycles with the same vertex set.

Chen, Erd\H{o}s and Staton~\cite{CES} observed that the
K\H{o}v\'ari--S\'os--Tur\'an theorem~\cite{KST} gives
$f_2(n)=O(n^{7/4})$, since $K_{4,4}$ contains two edge-disjoint
Hamilton cycles. As noted in~\cite{cycles}, a result of
Janzer~\cite{Janzer} on blow-ups of even cycles gives
$f_2(n)\le n^{3/2+o(1)}$. Chakraborti, Janzer, Methuku and
Montgomery~\cite{cycles} proved a much stronger bound for every
fixed $k\ge2$. They showed that $f_k(n)=O_k(n(\log n)^t)$ for
some absolute constant $t$ and asked whether $O_k(n\log\log n)$
edges suffice.

The union of $k$ edge-disjoint cycles on the same vertex set is
$2k$-regular. This connects the question to the Erd\H{o}s--Sauer
problem on regular subgraphs. Janzer and Sudakov~\cite{JS} proved
that $O_r(n\log\log n)$ edges force an $r$-regular subgraph for
every fixed $r\ge3$. Chakraborti, Janzer, Methuku and
Montgomery~\cite{reg} determined the dependence on $r$, showing
that the number of edges needed is $\Theta(r^2n\log\log n)$ for
$n$ sufficiently large in terms of $r$.

Taking $r=2k$ gives $f_k(n)=\Omega(k^2n\log\log n)$. Our main
result shows that this lower bound is tight up to an absolute
constant factor, answering the question of Chakraborti, Janzer,
Methuku and Montgomery.

\Needspace{5\baselineskip}
\pdfbookmark[2]{The main result}{thm-main}
\begin{theorem}\label{main}
There exist absolute constants $c,C>0$ such that for every integer
$k\ge 2$ and every $n\ge n_0(k)$,
\[
          ck^2n\log\log n\le f_k(n)\le Ck^2n\log\log n.
\]
\end{theorem}

\Needspace{6\baselineskip}
\head{Motivation}
Suppose we have found a $2k$-regular bipartite graph. By Hall's
theorem, we can partition its edges into $2k$ perfect matchings.
Pairing these matchings gives $k$ spanning $2$-regular graphs.
The difficulty is that each of them may consist of many cycles.

Our idea is to choose the common vertex set first, by counting
perfect matchings. On this set we find $k$ edge-disjoint regular
bipartite graphs of sufficiently large constant degree. This
leaves us several choices of edges at each vertex. We can then
look for a Hamilton cycle in each graph separately.

\head{Organization of the paper}
In \cref{sec:overview}, we give an overview of the proof of
\cref{main}. In \cref{sec:degrees}, we reduce the problem to
bipartite graphs of bounded degree. In \cref{sec:factors}, we
find the regular subgraphs on a common vertex set. In
\cref{sec:joining}, we show how to find a Hamilton cycle in each
of these subgraphs, assuming a lemma on covering vertices by
disjoint paths. We prove this lemma in \cref{sec:cover}.
Appendix~\ref{app:reserve} contains the proof of an auxiliary
lemma used in \cref{sec:factors}.

\Needspace{8\baselineskip}
\section{Proof overview}\label{sec:overview}

The lower bound in \cref{main} follows from the construction of
Chakraborti, Janzer, Methuku and Montgomery~\cite[Proposition~1.6]{reg}.
For $r=2k$ and $\log_2 n\ge r^2$, they give an $n$-vertex graph
with no $r$-regular subgraph and average degree at least
\[
    c' r^2\log_2\left(\frac{\log_2 n}{r}\right)
      \ge \tfrac12 c' r^2\log_2\log_2 n
\]
for an absolute constant $c'>0$. The union of $k$ edge-disjoint
cycles on the same vertex set would be $r$-regular.

For the upper bound, we need more than a $2k$-regular subgraph.
To see this, take two disjoint copies of $K_{2k,2k}$. In the $i$th
copy delete an edge $x_iy_i$, where $x_i$ is on the left and $y_i$
is on the right, and add $x_1y_2$ and $x_2y_1$. The resulting
graph is connected and $2k$-regular. If $k$ edge-disjoint cycles
had the same vertex set $U$, they would use every edge incident
with $U$. By connectedness, $U$ would be the whole vertex set.
But every Hamilton cycle must use both edges between the two copies.

We instead choose a set $U$ on which we can find $k$ edge-disjoint
regular bipartite graphs, each spanning $U$. We ensure that each
of these graphs has large girth and enough edges across every cut
to find a Hamilton cycle. We divide the proof into five steps.

\head{Step 1. Avoiding short cycles}
Put $r=2k$ and $h=Ar$, where $A$ is a sufficiently large absolute
constant. Suppose that an $n$-vertex graph of average degree at least
$C_1h^2\ln\ln n$ contains no $k$ edge-disjoint cycles with the same
vertex set, where $C_1$ is a large absolute constant.
In particular, the graph contains no $K_{r,r}$,
since $K_{r,r}$ itself contains $k$ edge-disjoint Hamilton cycles.

We would like to find a bipartite subgraph of maximum degree at
most $h$, average degree at least $h/3$ and large girth. It turns
out that we can allow this subgraph to contain short cycles. At each
vertex on the right, we partition the incident edges into sets of
size at most $r$, which we call \emph{blocks}. We only require that
every short cycle contains two edges in the same block. Thus, to
avoid all short cycles in a subgraph, it suffices to take at most
one edge from each block.

We distinguish two cases according to the degrees. In the first
case, we count short cycles in small neighbourhoods, keep edges
independently at random and delete one edge from each remaining
short cycle. An $h$-regular subgraph of the resulting graph would
have the desired properties with every block of size one. If no
such subgraph exists, we obtain a lower bound on the average
degree of a much smaller subgraph.
Repeating the argument and applying the bound in~\cite{cycles}
gives a contradiction.

In the second case, we add the vertices on
the right one at a time. When we add a vertex $y$, two of its new
edges $xy$ and $x'y$ can form a short cycle with the old edges only
if $x$ and $x'$ are already close. We put these two edges in the
same block. We show that we have enough choices for $y$ to keep
all the blocks small.

\head{Step 2. Choosing the common vertex set}
Let $J$ be the bipartite graph obtained in Step~1. For a set $W$ of
$2j$ vertices, let $m(W)$ be the number of perfect matchings in
$J[W]$, where $m(\varnothing)=1$. A natural choice would be to
maximise $m(W)^{1/j}$ over all nonempty sets of even size.
Let $U$ be such a maximiser, write $|U|=2t$ and put
$\rho=m(U)^{1/t}$. For a uniformly chosen perfect matching $M$
of $J[U]$ and an edge $xy$ of $J[U]$,
we have
\[
     \Pr(xy\in M)=\frac{m(U\setminus\{x,y\})}{m(U)}
                   \le\frac{\rho^{t-1}}{\rho^t}=\frac1\rho.
\]
A counting argument gives $\rho=\Omega(h)$, so each edge is
used with probability $O(1/h)$.

We also need many matching edges across each cut, on average. For
this purpose we make a small change to the choice of $U$. Let $T$
be an upper bound on $\ln |V(J)|$ and choose $U$ to maximise
\[
                       m(W)^{1/j}j^{-1/T}.
\]
The extra factor lies between $1/e$ and $1$ and slightly favours
smaller sets. To see why this helps, suppose first that no edge of
$J[U]$ joins $S$ to $U\setminus S$, where both sets are nonempty.
Then $m(U)=m(S)m(U\setminus S)$. Hence for at least one of the
two sides $W$ we have $m(W)^{2/|W|}\ge m(U)^{2/|U|}$.
The extra factor makes that side a strictly better choice than $U$,
a contradiction.

More generally, once we specify the matching edges across a cut,
the remaining matching can be chosen separately on the two sides.
Let $p_e$ be the probability that a uniform perfect matching on
the new set $U$ uses $e$. Counting the choices on both sides gives
\[
    \sum_{e\ni v}p_e=1\quad(v\in U),\qquad p_e=O(1/h),\qquad
    \sum_{e\in\partial S}p_e\ge\frac{|S|}{8T^2}
          \quad\text{if } |S|\le |U|/2.
\]
Here $\partial S$ consists of the edges of $J[U]$ with exactly one
endpoint in $S$.

\head{Step 3. Finding regular subgraphs on $U$}
The first two properties allow us to multiply the $p_e$ by a common
factor of order $h$ so that the resulting weights are at most one
and every vertex has the same weighted degree. The third property
ensures that every cut has large weight.

We now find edge-disjoint regular spanning subgraphs one at a time.
Two requirements are easy to combine. We can prescribe the degree
at each vertex and use at most one edge of each block by a standard
flow argument. The difficulty is that the resulting graph could
have very few edges across some cut.

We therefore choose some edges in advance and insist that the flow
uses all of them. These edges alone give the expansion we need.
We also set aside some edges for later rounds. The existence of a
choice which works for all cuts, and more generally for all real
functions on the vertices, follows from a theorem of
Bownik~\cite{Bownik}. We apply the Hamiltonicity lemma of
\cref{sec:joining} to each of the resulting graphs.

\head{Step 4. Joining disjoint paths into a Hamilton cycle}
We now explain how to find one Hamilton cycle. Suppose we can set
aside a small subgraph
$\Gamma$ with a set $A$ of distinguished vertices, called
\emph{terminals}. We wish to cover all vertices outside $\Gamma$ by
disjoint paths whose endpoints are precisely the vertices of $A$.
Each path should have one endpoint on each side of the bipartition.

The difficulty is that we must choose $\Gamma$ before we know which
terminals will be paired by these paths. We build $\Gamma$ from a
sequence of graphs called \emph{switches}. Each switch has two
distinguished vertices on each side, called \emph{ports}. We can
cover the switch by two disjoint paths which pair the left ports
with the right ports in either of the two possible ways. We join
a right port of each switch except the last to a left port of the
next switch by a path. The unused ports are the terminals.

Contract each switch to a vertex. View each path between terminals
and each path joining consecutive switches as an arc directed from
its right endpoint to its left endpoint. We obtain a
connected directed multigraph in which every vertex has
indegree and outdegree two. An Euler tour tells us which pairing to
use at each switch. In this way we obtain a single cycle through
all the vertices, whatever the pairing given by the paths.

\head{Step 5. Finding the paths}
Let $W$ consist of the vertices outside $\Gamma$ together with $A$.
We find two edge-disjoint matchings $M$ and $F$ covering precisely
$W\setminus A$ and $W$, respectively. In $M\cup F$, the vertices in
$A$ have degree one and all other vertices of $W$ have degree two.
Hence we obtain paths with exactly the required endpoints, possibly
together with some cycles.

We keep $M$ fixed and choose $F$ in a regular graph $G$ on $W$
which contains no edge of $M$. On any cycle of $G$ whose edges
are alternately in and outside $F$, we can exchange the two sets of
edges and still have a perfect matching. A single exchange may
create new cycles in $M\cup F$. We therefore identify short segments
of alternating walks, possibly whole cycles, whose absence rules out
every cycle in $M\cup F$. By counting how many ways we can make and reverse a
collection of exchanges, we show that some perfect matching avoids
all these segments.

\head{Notation}
All graphs are finite and simple unless otherwise stated. For a
graph $J$, we write $|J|=|V(J)|$ and $e(J)=|E(J)|$. We write
$B_i(U)$ for the set of vertices at distance at most $i$ from $U$
in the graph under consideration. The length of a path or walk is
its number of edges. All logarithms are natural unless otherwise
specified. We often use a parameter $T$ such that $|J|\le e^T$.
This allows us to keep $T$ unchanged when passing to a subgraph.
Unless otherwise stated, the constants implicit in our estimates
may depend on the fixed parameters.

\Needspace{8\baselineskip}
\section{A reduction to bipartite graphs of bounded degree}\label{sec:degrees}

In this section, we reduce the upper bound in \cref{main} to a
problem on bipartite graphs of maximum degree $O(k)$. We would like
to find such a graph with large girth. For our purpose, it suffices
to have a simple rule for choosing edges which guarantees that the
resulting subgraph has large girth.

Let $G$ be a bipartite graph with parts $X$ and $Y$. We refer to
the vertices in $X$ and $Y$ as left and right vertices, respectively.
For each $y\in Y$, partition the edges incident with $y$ into sets
which we call \emph{blocks}. We shall require that
\begin{equation*}\tag{$\mathrm{B}_g$}\label{blocks}
 \text{every cycle of length at most $g$ contains two edges in the same block.}
\end{equation*}
Thus, any subgraph containing at most one edge from each block has
girth greater than $g$. In particular, if $G$ itself has girth
greater than $g$, we may take each edge to be a block.

\Needspace{9\baselineskip}
\begin{proposition}\label{target}
There exists an absolute positive integer $A$ such that the following
holds. For every integer $k\ge2$, let $r=2k$, $h=Ar$ and let $T$ be
sufficiently large in terms of $k$. Let $G$ be a bipartite graph on
at most $e^T$ vertices with maximum degree at most $h$ and average
degree at least $h/3$. Suppose that the edges at each right vertex
can be partitioned into blocks of size at most $r$ satisfying
\eqref{blocks} with $g=\lceil(\ln T)^2\rceil$. Then $G$ contains
$k$ pairwise edge-disjoint cycles with the same vertex set.
\end{proposition}

We prove \cref{target} in \cref{sec:factors}. Here we show that
every graph with sufficiently many edges contains either the desired
cycles or a subgraph satisfying the assumptions of \cref{target}.
We first prove a lemma on matchings which will be used in both
sections.

\Needspace{6\baselineskip}
\subsection{Choosing a vertex set by counting matchings}

We shall apply the following lemma to two families of sets. One is
the edge set of a graph. The other consists of the neighbourhoods of
the right vertices of a bipartite graph in which every right vertex
has the same degree. In the latter case, two right vertices may have
the same neighbourhood, so we allow repeated sets.

Let $\mathcal F$ be a family of $b$-element subsets of an $N$-element
set $V$, where $b\ge2$. We give the members of $\mathcal F$ distinct
labels and count repeated sets with their multiplicities. The degree
of $v\in V$ is the number of members containing $v$. A \emph{perfect
matching on $U$}, where $U\subseteq V$, is a collection of pairwise
disjoint members of $\mathcal F$ whose union is $U$.

\Needspace{9\baselineskip}
\begin{lemma}\label{weights}
Let $T\ge1$ and $N\le e^T$. Suppose that the average degree of
$\mathcal F$ is $u>0$ and its maximum degree is $\mu u$. Then there
exists a nonempty set $U\subseteq V$ which admits a perfect matching
and has the following property. Choose a perfect matching $M$ on $U$
uniformly at random and let $p_e=\Pr(e\in M)$ for each $e\in\mathcal F$.
Then
\begin{equation}\label{point-weights}
 p_e\le \frac{C_b\mu^{b-1}}{u}\quad(e\in\mathcal F),
 \qquad \sum_{e\ni v}p_e=1\quad(v\in U),
\end{equation}
where $C_b$ depends only on $b$.

Moreover, if $\mathcal F$ is the edge set of a simple graph and $T$
is sufficiently large, then we may choose $U$ such that, for every
$S\subseteq U$ with $|S|\le |U|/2$,
\begin{equation}\label{cut-weight}
 \sum_{e\in\partial S}p_e\ge\frac{|S|}{8T^2},
\end{equation}
where $\partial S$ is the set of edges between $S$ and $U\setminus S$.
\end{lemma}

\begin{proof}
For $W\subseteq V$, let $m(W)$ denote the number of perfect matchings
on $W$, with $m(\varnothing)=1$. Among all sets $W$ of size $bj$,
where $j$ ranges over the positive integers with $bj\le N$, choose
$U$ maximising
\[
 m(W)^{1/j}j^{-1/T}.
\]
Since $\mathcal F$ is nonempty, $m(U)\ge1$. Write $|U|=bt$ and
$\rho=m(U)^{1/t}$. The factor $j^{-1/T}$ lies between $1/e$ and $1$.
Thus it costs us little in the estimate for $\rho$, but it gives a
better upper bound on the number of perfect matchings on small
subsets of $U$. We shall use this extra factor to prove
\eqref{cut-weight}.

We first give a lower bound on $\rho$. Following the counting
argument of Chakraborti, Janzer, Methuku and
Montgomery~\cite[Lemma~3.7 and the proof of Lemma~3.5, p.~10]{reg},
let $j=\lceil N/(2b^2\mu)\rceil$ and choose $j$ disjoint members of
$\mathcal F$ one by one. Since $|\mathcal F|=Nu/b$, at each step
the members already chosen meet at most
\[
 b(j-1)\mu u<\frac{Nu}{2b}=\frac{|\mathcal F|}{2}
\]
members of $\mathcal F$. Hence there are at least
$(Nu/(2b))^j/j!\ge (Nu/(2bj))^j$ matchings of size $j$. Grouping
them according to the set of vertices they cover, we find a set $W$
of size $bj$ such that
\[
 m(W)^{1/j}\ge\frac{Nu}{2bj}\binom{N}{bj}^{-1/j}
 \ge\frac{Nu}{2bj}\left(\frac{bj}{eN}\right)^b
 \ge\frac{b\mu u}{(2eb\mu)^b}.
\]
By the choice of $U$, we obtain
\begin{equation}\label{density}
 \rho\ge\frac{b\mu u}{e(2eb\mu)^b},
 \qquad m(W)\le\rho^j(j/t)^{j/T}
 \quad\text{for every $W$ with $|W|=bj$, $j\ge1$.}
\end{equation}
For any $e\in\mathcal F$ contained in $U$, the number of perfect
matchings on $U$ containing $e$ is exactly $m(U\setminus e)$. Thus
\[
 p_e=\frac{m(U\setminus e)}{m(U)}
 \le\frac{\rho^{t-1}}{\rho^t}=\frac1\rho,
\]
where we use $m(\varnothing)=1$ if $t=1$. Clearly, $p_e=0$ if
$e\not\subseteq U$. Since $M$ covers each vertex of $U$ exactly
once, this proves \eqref{point-weights}.

Suppose now that $\mathcal F$ is the edge set of a simple graph.
Fix $S\subseteq U$ with $s=|S|\le t$ and let $X=M\cap\partial S$.
We wish to show that $\E|X|$ is large. For a fixed matching
$F\subseteq\partial S$ of size $i$, the event $X=F$ means that the
remaining edges of $M$ form perfect matchings on $S\setminus V(F)$
and $(U\setminus S)\setminus V(F)$. These two matchings have
$(s-i)/2$ and $t-(s+i)/2$ edges, respectively. If these numbers
are integers, then \eqref{density} gives
\[
 \Pr(X=F)=
 \frac{m(S\setminus V(F))\,m((U\setminus S)\setminus V(F))}{m(U)}
 \le \rho^{-i}2^{-(s-i)/(2T)}.
\]
Indeed, the two matchings have $t-i$ edges in total, and the first
one has at most $t/2$ edges. The same bound holds trivially if
$X=F$ is impossible.

We sum this bound over $F$, multiplying each term by $e^{-2T|F|}$
to account for the number of choices of the crossing edges. Since
the graph is simple, $|\partial S|\le s|U|\le se^T$. By Jensen's
inequality and the binomial theorem,
\begin{align*}
 e^{-2T\E|X|}&\le \E e^{-2T|X|}\\
 &\le 2^{-s/(2T)}
 \sum_{i=0}^{|\partial S|}\binom{|\partial S|}{i}
       \bigl(\rho^{-1}2^{1/(2T)}e^{-2T}\bigr)^i\\
 &=2^{-s/(2T)}\bigl(1+\rho^{-1}2^{1/(2T)}e^{-2T}\bigr)^{|\partial S|}\\
 &\le \exp\left(-\frac{s\ln 2}{2T}+2se^{-T}\right)
 \le e^{-s/(4T)}
\end{align*}
for sufficiently large $T$, where we used $\rho\ge1$. Taking
logarithms gives $\sum_{e\in\partial S}p_e=\E|X|\ge s/(8T^2)$,
as desired.
\end{proof}

\Needspace{6\baselineskip}
\subsection{Finding the required bipartite subgraph}

\begin{proof}[Proof of the upper bound in \cref{main} assuming \cref{target}]
Fix $k\ge2$ and let $r=2k$ and $h=Ar$, where $A$ is given by
\cref{target}. Let $n$ be sufficiently large in terms of $k$ and
write $L=\ln\ln n$. Suppose, for a contradiction, that $G_0$ is an
$n$-vertex graph of average degree at least $C_1h^2L$ containing no
$k$ edge-disjoint cycles with the same vertex set. Here $C_1$ is a
sufficiently large absolute constant.

We first observe that $G_0$ is $K_{r,r}$-free. Indeed, label the
vertices in each part of $K_{r,r}$ by the elements of
$\mathbb Z/r\mathbb Z$. For $0\le i<r$, let $M_i$ be the perfect
matching joining each left vertex $x$ to the right vertex $x+i$.
For each $0\le i<r-1$, the graph $M_i\cup M_{i+1}$ is a Hamilton
cycle, since following an edge of $M_{i+1}$ and then an edge of
$M_i$ takes $x$ to $x+1$. Hence
the $k$ cycles $M_{2i}\cup M_{2i+1}$, $0\le i<k$, have the desired
property.

\head{Partitioning one part according to degrees}
Let $d_*=\lfloor C_1h^2L/4\rfloor$ and $t_0=\lceil L^4\rceil$.
We follow the proof of~\cite[Theorem~1.4, p.~11]{reg}, with $h$ in
place of their $r$ and a larger choice of $t_0$. We claim that
$G_0$ contains a bipartite subgraph satisfying one of the following
two conditions.
\begin{enumerate}[label=(\roman*)]
 \item The maximum degree is at most $2^{t_0}$ and the average
       degree is at least $d_*/2$.
 \item Every right vertex has degree $h$. The average degree of the
       left vertices is $u\ge2^{t_0/2}$ and their maximum degree is
       at most $u^{1+1/(2h)}$.
\end{enumerate}

By taking a largest cut of $G_0$, we obtain a bipartite subgraph
with at least $e(G_0)/2\ge nd_*$ edges. Repeatedly delete vertices
of degree less than $d_*$. Since this deletes fewer than $nd_*$
edges, the remaining graph is nonempty. Denote its parts by $X$ and
$Y$, where $|X|\le|Y|$. For each $y\in Y$, keep exactly $d_*$ edges
incident with $y$ and delete the others. The resulting graph has
$d_*|Y|$ edges.

If at least half of these edges meet vertices in $X$ of degree at
most $2^{t_0}$, then these edges give (i). Indeed, they span at
most $2|Y|$ vertices and $d_*\le 2^{t_0}$. Otherwise, let
$t_i=(1+1/(3h))t_{i-1}$ for $i\ge1$ and stop at the first $i$ for
which $t_i\ge\log_2 n$. For each $i\ge1$ in this range, put
\[
 X_i=\{x\in X:2^{t_{i-1}}<d(x)\le 2^{t_i}\}.
\]
There are $O(hL)$ such classes, and together they meet more than
$d_*|Y|/2$ edges. By the choice of $C_1$, some class $X_i$ meets
at least $2h|Y|$ edges.

Consider the graph between $X_i$ and $Y$. Delete all vertices of
$Y$ having fewer than $h$ neighbours in $X_i$. This removes at
most $h|Y|$ edges, so at least half of the edges remain. For each
remaining vertex in $Y$, keep exactly $h$ of its incident edges.
Since we keep at least an $h/d_*$ proportion of the edges in this
last step, the new average degree $u$ on $X_i$ satisfies
\[
 u\ge \frac{h}{2d_*}2^{t_{i-1}},
 \qquad
 \log_2 u\ge t_{i-1}-\log_2(2d_*/h)
             =t_{i-1}-o(t_{i-1}/h).
\]
Here we used $t_{i-1}\ge L^4$ and the fact that $h$ is fixed.
In particular, $u\ge 2^{t_0/2}$ and
$(1+1/(2h))\log_2 u\ge (1+1/(3h))t_{i-1}=t_i$. As every vertex
in $X_i$ has degree at most $2^{t_i}$, we obtain (ii).

\head{Case (i)}
Let $q=\lfloor L^{1/3}\rfloor$ and $\Delta=2^{t_0}$. We apply a
result of Janzer and Sudakov~\cite[Theorem~5.3]{JS} with parameters
$r,q,\Delta$, in this order. Indeed, our bipartite graph is
$K_{r,r}$-free, has maximum degree at most $\Delta$, and its average
degree is at least $d_*/2$, which is larger than
\[
 80q^2\log_2\log_2\Delta=O(L^{2/3}\ln L)=o(L).
\]
We obtain a bipartite subgraph $P$ of maximum degree $D$ and
average degree at least
\[
 \max\left\{\frac{D}{64},\frac{q}{160(r+1)\log_2 q}\right\}
 \ge L^{1/4}.
\]

We would like to delete all short cycles in $P$ while keeping
enough edges to find an $h$-regular subgraph. To see how many
edges we can keep, observe that every short cycle through a vertex
$v$ lies in a small ball around $v$. If every such ball is sparse,
we can bound the number of short cycles through each vertex. If
some ball is dense, we can repeat the argument on a much smaller
graph, where \cref{target} requires a smaller girth.

For a positive integer $m$, let $a(m)$ be the largest average
degree of a subgraph of $P$ on at most $m$ vertices. For $m$
sufficiently large in terms of $h$, put
\[
 g=\lceil(\ln\ln m)^2\rceil\qquad\text{and}\qquad M(m)=D^{g+1}.
\]
We claim that there is a constant $C_h$ depending only on $h$ such
that
\begin{equation}\label{ball-recurrence}
 a(m)\le C_h\sqrt{D\,a(M(m))}\,\ln\ln D.
\end{equation}

Let $J$ be a subgraph of $P$ on at most $m$ vertices with average
degree $a(m)$ and write $M=M(m)$. Fix $v\in V(J)$. The ball of
radius $g$ around $v$ in $J$ has at most $M$ vertices. Every
subgraph of this ball has a vertex of degree at most $a(M)$.
Repeatedly remove such a vertex and direct its incident edges
towards its remaining neighbours. This gives an orientation of the
ball in which every vertex has outdegree at most $a(M)$.

Let $B=\sqrt{D\,a(M)}$. We claim that for $3\le j\le g$ there are
at most $(2B)^j$ cycles of length $j$ through $v$. Indeed, we may
traverse each such cycle starting at $v$ so that at least half of
its edges are traversed in their assigned direction. There are at
most $2^j$ choices for the set of steps on which we follow the
orientation. At each of these steps there are at most $a(M)$
choices for the next vertex, and at every other step there are at
most $D$ choices. Since $a(M)\le D$, each choice of steps gives
at most $(Da(M))^{j/2}=B^j$ walks, proving the claim.

Now keep each edge of $J$ independently with probability $1/(4B)$.
For each vertex, the expected number of cycles of length at most
$g$ through it in the resulting graph is at most
\[
 \sum_{j=3}^g (2B)^j(4B)^{-j}=\sum_{j=3}^g 2^{-j}<1.
\]
Thus the expected number of such cycles is at most $|J|$. Deleting
one edge from each of them, we obtain, for some choice of the
random edges, a graph $J'$ with girth greater than $g$ and at least
$e(J)/(4B)-|J|$ edges. In particular, its average degree is at
least $a(m)/(4B)-2$.

If $J'$ contains an $h$-regular subgraph, then we can apply
\cref{target} to this subgraph with $T=\ln m$, taking each edge
as a block. This contradicts our assumption on $G_0$. Thus $J'$
has no $h$-regular subgraph. Since its maximum degree is at most
$D$, a result of Janzer and Sudakov~\cite[Theorem~1.2]{JS} gives
\[
 \frac{a(m)}{4B}-2\le \frac{2e(J')}{|J'|}=O_h(\ln\ln D),
\]
which proves \eqref{ball-recurrence}.

We apply \eqref{ball-recurrence} twice, first with $m=n$ and then
with $m=m_1=M(n)$. Let $m_2=M(m_1)$. Since $L\le D^4$, we have
\[
 \ln m_1=O(L^2\ln D)=O(D^9)
 \qquad\text{and}\qquad
 \ln m_2=O((\ln\ln m_1)^2\ln D)=O((\ln D)^3).
\]
Every subgraph of $P$ is a subgraph of $G_0$ and hence contains no
$k$ edge-disjoint cycles with the same vertex set. Applying the
bound of Chakraborti, Janzer, Methuku and
Montgomery~\cite[Theorem~2]{cycles} to subgraphs on at most $m_2$
vertices gives $a(m_2)\le(\ln D)^{O(1)}$. Consequently,
\[
 \frac{D}{64}\le a(n)
 \le C_h^{3/2}D^{3/4}a(m_2)^{1/4}(\ln\ln D)^{3/2}=o(D),
\]
a contradiction.

\head{Case (ii)}
Let $G$ denote the bipartite graph in (ii). We shall construct a
subgraph of $G$ by adding right vertices one at a time. For each
new vertex we keep only $h/2$ of its incident edges. We need to
ensure that no left vertex receives too many edges and that we can
partition the new edges into small blocks satisfying \eqref{blocks}.

Apply \cref{weights} to the family of neighbourhoods $N_G(y)$ of
the right vertices $y$, with each set labelled by $y$. Here $b=h$,
$T=\ln n$ and $\mu\le u^{1/(2h)}$. We obtain a set $U$ of $N$ left
vertices and weights $p_y$ on the right vertices, where $p_y=0$ if
$N_G(y)\not\subseteq U$. By \eqref{point-weights},
\[
 \sum_{y\in N_G(x)}p_y=1\quad(x\in U),\qquad
 \sum_y p_y=\frac Nh,\qquad
 p_y=O_h(\mu^{h-1}/u)=O_h(u^{-1/2})\le 2^{-L^3}.
\]
The second equality follows by summing the first over $x\in U$,
since each $y$ of positive weight is counted $h$ times. For the
last inequality we used $u\ge 2^{L^4/2}$.

Set $g=\lceil L^2\rceil$. Start with the empty graph on $U$ and
add $N/2$ distinct right vertices, keeping the maximum degree at
most $h$ throughout. Note that $h\mid N$ by the choice of $U$ and
$h$ is even. Suppose that we have added fewer than $N/2$ right
vertices, and let $H$ be the graph constructed so far. We show that
we can choose one more right vertex of positive weight.

\emph{The degree condition.}
Let $S$ be the set of vertices in $U$ of degree $h$ in $H$. Since
$e(H)<Nh/4$, we have $|S|<N/4$. We exclude every right vertex $y$
of positive weight with fewer than $h/2$ neighbours in $U\setminus S$
in $G$. Each such vertex has more than $h/2$ neighbours in $S$.
Hence the total weight of the excluded vertices is at most
\[
 \frac{2}{h}\sum_{x\in S}\sum_{y\in N_G(x)}p_y
 =\frac{2|S|}{h}<\frac{N}{2h}.
\]

\emph{The distance condition.}
We also exclude the right vertices already used and every right
vertex $y$ for which some ball of radius $rg$ in $H$ centred at a
vertex of $U$ contains at least $r$ vertices of $N_G(y)$. There
are $N$ possible centres, and each ball has at most $(h+1)^{rg}$
vertices. Since $G$ is $K_{r,r}$-free, any $r$ left vertices have
fewer than $r$ common neighbours in $G$. Thus these additional
exclusions have total weight at most
\[
 \bigl(N+rN(h+1)^{r^2g}\bigr)2^{-L^3}=o(N/h),
\]
where the last equality follows from $g=\lceil L^2\rceil$ and the
fact that $h$ and $r$ are fixed.

As the total weight is $N/h$, there exists a right vertex $y$ of
positive weight which satisfies both conditions. Choose a set $Z$
of $h/2$ neighbours of $y$ in $U\setminus S$. To define the blocks
at $y$, form an auxiliary graph on $Z$ in which $x$ and $x'$ are
adjacent if their distance in $H$ is at most $g$. For each component
of the auxiliary graph, put the edges from $y$ to its vertices in
one block. If a component had at least $r$ vertices, it would
contain a tree on $r$ vertices. Any two vertices of this tree
would be at distance at most $(r-1)g$ in $H$, contradicting the
distance condition. Thus every block has size less than $r$. We
now add $y$ and the edges from $y$ to $Z$.

After $N/2$ steps, consider any cycle of length at most $g$ in the
resulting graph. Let $y$ be the last right vertex of this cycle to
be added and let $x,x'$ be its two neighbours on the cycle. At
the time we chose $y$, the remaining edges of the cycle already
formed a path of length at most $g-2$ from $x$ to $x'$. Hence $x$ and $x'$
were adjacent in the auxiliary graph, so $xy$ and $x'y$ belong to
the same block. This proves \eqref{blocks}.

The resulting subgraph of $G_0$ has $3N/2\le n$ vertices and
$Nh/4$ edges. Its average degree is $h/3$ and its maximum degree
is at most $h$. Applying \cref{target} with $T=\ln n$ gives the
desired contradiction in Case~(ii) as well. Since $h=2Ak$ and
both $A$ and $C_1$ are absolute constants, this proves the upper
bound in \cref{main}.
\end{proof}

\Needspace{8\baselineskip}
\section{Regular subgraphs on the same vertex set}\label{sec:factors}

We now prove \cref{target}. By \cref{weights}, we can find a vertex
set $U$ and assign weights to the edges inside $U$ so that the
weighted degrees are equal and every cut has large weight. Our aim
is to find several edge-disjoint regular graphs on $U$, each of
which still has many edges across every cut and contains at most
one edge from each block. We first state the lemma we use for this
purpose and show how it implies \cref{target}.

\Needspace{7\baselineskip}
\subsection{Weights and cuts}

Let $J$ be a bipartite graph with parts $L$ and $R$. Give each edge
$e$ a positive weight $w_e$. For $P\subseteq E(J)$, let
$w(P)=\sum_{e\in P}w_e$. Write $d_w(v)$ for the sum of the weights
of all edges incident with $v$.

We shall use the following way to count the edges of a cut.
Assign a real number $f_x$ to each vertex $x$ and put
\[
    \energy_P^w(f)=\sum_{xy\in P} w_{xy}(f_x-f_y)^2.
\]
We write $\energy(f)=\energy_{E(J)}^w(f)$ and omit the superscript
$w$ when all edges in the sum have weight one. For a subgraph $F$,
we also write $\energy_F(f)$ for $\energy_{E(F)}(f)$.
If $f=\mathbf1_U$ is the indicator of a vertex set $U$, then the
only edges contributing to this sum are those with exactly one
endpoint in $U$. In particular,
\[
        \energy(\mathbf1_U)=w(\partial U)
        \qquad\text{and}\qquad
        \energy(\mathbf1_{\{v\}})=d_w(v).
\]

We also use this sum to measure how well a random walk mixes.
Suppose that every vertex has positive weighted degree. In the
weighted random walk, a step from $x$ goes to a neighbour $y$ with
probability $w_{xy}/d_w(x)$. We call $1-\lambda_2$ the
\emph{spectral gap}, where $\lambda_2$ is the second largest
eigenvalue of the transition matrix in decreasing order.
By the variational formula for the second eigenvalue~\cite{Cheeger},
the spectral gap is the largest $\gamma$ such that
\begin{equation}\label{rayleigh}
    \energy(f)\ge \gamma\min_{z\in\mathbb R}
                      \sum_v d_w(v)(f_v-z)^2
                      \qquad\text{for every }f.
\end{equation}
If all weighted degrees are $D$, the minimum is attained at the
mean of $f$. Subtracting this mean does not change any difference
$f_x-f_y$. Thus it suffices to consider $f$ with
$\sum_v f_v=0$, written $f\perp\mathbf1$, and the right-hand side
then equals $\gamma D\|f\|_2^2$, where $\|f\|_2^2=\sum_v f_v^2$.
For $S\subseteq V(J)$, we also write $\|f\|_S^2=\sum_{v\in S}f_v^2$.

To find a regular subgraph, we need to distinguish the two directions
in which an edge can cross a cut. Direct all edges from $L$ to $R$.
For $U\subseteq V(J)$, let $\partial^+ U$ be the set of edges leaving
$U$ and put
\[
  \sigma(U)=|U\cap L|-|U\cap R|,\qquad
  W_U=w(\partial U),\qquad W_U^+=w(\partial^+ U).
\]
If every vertex has weighted degree $D$, then
\[
                  D\sigma(U)=W_U^+-(W_U-W_U^+)=2W_U^+-W_U.
\]
Indeed, when we subtract the sum of the weighted degrees on $U\cap R$
from the corresponding sum on $U\cap L$, every edge inside $U$
cancels. The following lemma only needs the weaker inequality
$D\sigma(U)\le 2W_U^+-W_U/2$. This will allow us to apply it again
in \cref{sec:joining} after deleting some vertices.

\Needspace{12\baselineskip}
\begin{lemma}\label{factors}
There exists an absolute constant $C_0$ such that the following
holds. Fix $a,D,c>0$ and a positive integer $r$ with $D\ge C_0r$.
Let $J$ be a nonempty bipartite graph of bounded maximum degree
with parts $L,R$ of equal size. Suppose that the edges at each
vertex of $R$ are partitioned into blocks of size at most $r$
satisfying \eqref{blocks}, where $g/\ln T\to\infty$ as $T\to\infty$.
Suppose further that there are weights $0<w_e\le 1$ such that
\begin{equation}\label{energy-and-cut}
 \energy(f)\ge cDT^{-a}\|f\|_2^2\quad(f\perp\mathbf1),
 \qquad D\sigma(U)\le 2W_U^+-\tfrac12 W_U\quad(U\subseteq V(J)).
\end{equation}
Then, for all sufficiently large $T$, there are $r$ pairwise
edge-disjoint spanning $d$-regular subgraphs of $J$, where
$d=\lfloor D/(8r)\rfloor$. Each of these subgraphs contains at most
one edge from each block and has spectral gap $\Omega(T^{-a})$.
\end{lemma}

\begin{proof}[Proof of \cref{target} assuming \cref{factors}]
Let $J$ be the graph in \cref{target}. Recall that $r=2k$ and $h=Ar$.
Since the average degree of $J$ is at least $h/3$ and its maximum
degree is at most $h$, we may apply \cref{weights} to $E(J)$ with
$b=2$ and $\mu\le 3$. We obtain a nonempty vertex set $U$ and
probabilities $p_e\le 1/(c_0h)$ for some absolute constant $c_0>0$.

In $J[U]$, keep only the edges with $p_e>0$ and give each such edge
weight $w_e=c_0h p_e$. Restrict each block to the remaining edges.
By \eqref{point-weights}, every weight is at most one and every
weighted degree is $D=c_0h$. In particular, the two parts have equal
size and the second inequality in \eqref{energy-and-cut} holds.
By \eqref{cut-weight}, for every nonempty $S\subseteq U$ with
$|S|\le |U|/2$, we have
\[
                   \frac{w(\partial S)}{D|S|}\ge\frac{1}{8T^2}.
\]
The minimum of the left-hand side over all such $S$ is the
conductance of the weighted graph. By Cheeger's inequality, its
spectral gap is at least $\frac12(8T^2)^{-2}$. This gives the first
inequality in \eqref{energy-and-cut} with $a=4$.

Since $D/r=c_0A$, we can choose the absolute constant $A$ large
enough that $D/r\ge C_0$ and $\lfloor c_0A/8\rfloor\ge d_0$.
By \cref{factors}, we obtain $r$ edge-disjoint $d$-regular graphs
on $U$, where $d=\lfloor c_0A/8\rfloor$. Each has girth greater
than $g$ by \eqref{blocks}. Let $H$ be one of these graphs.
Its spectral gap is at least $c_1/T^4$ for some constant $c_1>0$.
For $S\subseteq U$ with $|S|\le |U|/2$, applying \eqref{rayleigh}
to $\mathbf1_S$ gives
\[
    |\partial_H S|\ge \frac{c_1 d}{T^4}|S|
          \left(1-\frac{|S|}{|U|}\right)
       \ge \frac{c_1 d|S|}{2T^4}.
\]
We may therefore apply \cref{ham} with $T^4$ in place of $T$
and $\alpha=c_1/2$, since $|U|\le e^{T^4}$ and
$g/\ln(T^4)\to\infty$.
Taking a Hamilton cycle in each of the first $k$ graphs gives the
required cycles on $U$.
\end{proof}

\Needspace{7\baselineskip}
\subsection{Choosing edges to keep in a regular subgraph}

Suppose that we wish to find just one regular spanning subgraph.
We first set aside some blocks and mark at most one edge in each of
them. We will keep every marked edge and complete the degrees using
only edges from the other blocks. We choose the marks so that they
alone give the required spectral gap. The edges set aside but left
unmarked will be available when we find the next regular subgraph.

To see which estimates we need, suppose that we set aside each
block with probability $1/8$. Given that a block is set aside, we
mark an edge $e$ of this block with probability $\theta w_e$, where
these choices are mutually exclusive. Let $P$ be the set of edges
in the blocks set aside, and let $C$ be the set of marked edges.
Then, for each fixed $f$,
\[
           \E\energy_P^w(f)=\frac18\energy(f)
           \qquad\text{and}\qquad
           \E\energy_C(f)=\frac{\theta}{8}\energy(f).
\]
The next lemma allows us to choose $P$ and $C$ so that both sums
are close to their expectations for every $f$ simultaneously. We
deduce it from a result of Bownik~\cite{Bownik} in
Appendix~\ref{app:reserve}.

\Needspace{11\baselineskip}
\begin{lemma}\label{reserve}
Let $J$ be a graph with edge weights in $(0,1]$. Suppose that for
some $D>0$ and every $xy\in E(J)$,
\begin{equation}\label{edge-cost}
                (f_x-f_y)^2\le\frac{32}{D}\energy(f)
                      \qquad\text{for every } f.
\end{equation}
Let the edges of $J$ be partitioned into blocks of size at most $s$,
and let $1/(4s)\le\theta\le1/(2s)$. If $D/s$ is sufficiently large,
then there is a union $P$ of blocks and a set $C\subseteq P$ containing
at most one edge from each block such that, for every $f$,
\begin{equation}\label{reservation}
     \frac{3}{32}\energy(f)\le Q(f)\le\frac{5}{32}\energy(f)
     \qquad\text{for both } Q=\energy_P^w
                   \text{ and } Q=\theta^{-1}\energy_C.
\end{equation}
\end{lemma}

We first verify \eqref{edge-cost} under the assumptions of
\cref{factors}. The following estimate will also be useful when we
delete vertices in \cref{sec:joining}.

\Needspace{8\baselineskip}
\begin{lemma}\label{lem:ball}
Suppose that every vertex of a weighted graph $J$ has weighted
degree at least $2D/3$. Let $U\subseteq V(J)$ and let $j$ be a
positive integer. If the edges of $J[B_j(U)]$ can be oriented so
that the total weight of the edges directed into each vertex is at
most $p\le D/12$, then for every $f$,
\begin{equation}\label{local-energy}
       \|f\|_U^2\le \frac{6}{D}\energy(f)+(4p/D)^j\|f\|_2^2.
\end{equation}
\end{lemma}

\begin{proof}
For $0\le i\le j$, put $S_i=\|f\|_{B_i(U)}^2$. If $i<j$, all
neighbours of a vertex $x\in B_i(U)$ lie in $B_{i+1}(U)$. Thus
the edges directed out of $x$ have total weight at least
$2D/3-p\ge D/2$. For each such edge $xy$, we have
\[
                      f_x^2\le 2(f_x-f_y)^2+2f_y^2.
\]
Multiplying by $w_{xy}$ and summing over all directed edges with
$x\in B_i(U)$, we obtain
\[
                      \frac{D}{2}S_i\le 2\energy(f)+2pS_{i+1}.
\]
Indeed, the coefficient of each $f_y^2$ in the second sum is at
most $2p$ by the choice of the orientation. Iterating gives
\[
 S_0\le \frac{4}{D}\energy(f)\sum_{i=0}^{j-1}(4p/D)^i
                  +(4p/D)^j S_j.
\]
Since $4p/D\le1/3$ and $S_j\le\|f\|_2^2$, the result follows.
\end{proof}

\Needspace{7\baselineskip}
\subsection{Completing the degrees}

\begin{proof}[Proof of \cref{factors}]
We first show that every vertex has weighted degree at least $2D/3$.
For $x\in L$, apply the cut condition in \eqref{energy-and-cut} to
$U=\{x\}$. We have $\sigma(U)=1$ and $W_U^+=W_U=d_w(x)$, so
$D\le 3d_w(x)/2$. For $y\in R$, take $U=V(J)\setminus\{y\}$ and
use $|L|=|R|$ to obtain the same bound.

\head{Step 1. Verifying \eqref{edge-cost}}
Fix $v\in V(J)$ and let $j=\lceil 2(a+2)\ln T\rceil$. To apply
\cref{lem:ball} with $U=\{v\}$, we show that the edges inside
$B_j(\{v\})$ can be oriented with indegree at most $2r$.

Colour these edges with $r$ colours so that edges of the same block
receive distinct colours. By \eqref{blocks}, each colour class has
girth greater than $g$. On the other hand, the ball has only
$T^{O(1)}$ vertices, since the maximum degree of $J$ is bounded.
A graph of minimum degree at least three and girth greater than $g$
has at least $2^{\lfloor g/2\rfloor}$ vertices, as can be seen by a
breadth-first search from any vertex. Since $g/\ln T\to\infty$,
every nonempty subgraph of each colour class has a vertex of degree
at most two.

In each colour class, repeatedly remove such a vertex and direct
all its remaining incident edges towards it. Every vertex receives
at most two edges of each colour. As $w_e\le1$, the total incoming
weight is at most $2r\le D/12$. Applying \cref{lem:ball} and using
the first inequality in \eqref{energy-and-cut}, for $f\perp\mathbf1$
we obtain
\[
 f_v^2\le\frac{6}{D}\energy(f)+2^{-j}\|f\|_2^2
 \le \left(6+\frac{2^{-j}T^a}{c}\right)\frac{\energy(f)}{D}
 \le\frac{8}{D}\energy(f)
\]
for all large $T$. Thus $(f_x-f_y)^2\le 2f_x^2+2f_y^2\le
32\energy(f)/D$. Subtracting the mean of $f$ proves
\eqref{edge-cost} for arbitrary $f$.

\head{Step 2. Finding one regular subgraph}
Having proved \eqref{edge-cost}, we may now use \cref{reserve}
with any partition of the edges at each right vertex into blocks
of size at most $s\le r$. This freedom will be useful in Step~3.
Let $d'$ be an integer such that $\theta=d'/D$ lies between
$1/(4s)$ and $1/(2s)$. Choose $P$ and $C$ as in \cref{reserve}.

We wish to find a spanning $d'$-regular subgraph $F$ containing $C$,
using no edge of $P\setminus C$ and at most one edge of every other
block. To do so, give each vertex of $L$ supply $d'$ and each vertex
of $R$ demand $d'$. We construct a directed network as follows.
\begin{itemize}
\item For each marked edge $xy$, require exactly one unit of flow
      from $x$ to $y$. Delete all edges of $P\setminus C$.
\item For each block outside $P$ at a vertex $y\in R$, add a new
      vertex $z$ of supply zero. For each edge $xy$ of this block,
      add the arc $xz$, and add a single arc $zy$ for the whole
      block. Give each of these arcs capacity one and lower bound
      zero.
\end{itemize}
An integral flow meeting all supplies and demands gives $F$, since
at most one unit can leave each new vertex $z$.

By the integral flow theorem with lower bounds~\cite{flow}, it
suffices to check that for every set of vertices in the network,
the total capacity leaving the set minus the required flow entering
it is at least its total supply minus its total demand. Fix such a
set and let $U$ be its set of original vertices. Its net supply
is $d'\sigma(U)$.

Consider a block outside $P$ containing an edge $xy$ leaving $U$.
At least one of $xz$ and $zy$ leaves the chosen set, regardless of
the position of $z$. Thus this block contributes at least one unit
of outgoing capacity. Since $2\theta s\le1$, this is at least
$2\theta$ times the weight of all edges of the block leaving $U$.
The required incoming flow is at most $|C\cap\partial U|$.
By \eqref{reservation} with $f=\mathbf1_U$, we have
\[
 w(P\cap\partial U)\le \tfrac{5}{32}W_U
 \qquad\text{and}\qquad
 |C\cap\partial U|\le \tfrac{5\theta}{32}W_U.
\]
Hence the outgoing capacity minus the required incoming flow is at
least
\begin{align*}
  2\theta W_U^+-2\theta w(P\cap\partial U)-|C\cap\partial U|
       &\ge 2\theta W_U^+-\tfrac{15\theta}{32}W_U\\
       &\ge \theta(2W_U^+-\tfrac12 W_U)
        \ge d'\sigma(U),
\end{align*}
where the last inequality follows from \eqref{energy-and-cut}.
This proves the existence of $F$.

Since $F$ contains all marked edges, for every $f$ we have
\[
        \energy_F(f)\ge\energy_C(f)\ge
                      \tfrac{3\theta}{32}\energy(f).
\]
As $F$ is $\theta D$-regular, \eqref{energy-and-cut} and
\eqref{rayleigh} give a spectral gap of at least
$(3c/32)T^{-a}$ in $F$.

\head{Step 3. Finding the remaining subgraphs}
Suppose first that $J$ is $D$-regular with all weights equal to one.
The graph obtained by deleting $E(F)$ is again regular. Moreover,
it contains every edge of $P\setminus C$. Consequently,
\[
 \energy_{J-E(F)}(f)\ge\energy_P(f)-\energy_C(f)
       \ge\frac{3-5\theta}{32}\energy(f)
       \ge\frac{1}{64}\energy(f).
\]
Here we used $\theta\le1/2$. Thus the remaining graph also has
spectral gap $\Omega(T^{-a})$.

For general weights, the edges of $F$ need not have the same total
weight at every vertex. We therefore first use Step~2 with each
edge as a separate block and with $d'=4rd$, where
$d=\lfloor D/(8r)\rfloor$. This is possible since
$1/4\le 4rd/D\le1/2$ for $D/r$ sufficiently large. We obtain a
spanning $4rd$-regular graph of spectral gap $\Omega(T^{-a})$.
At this point the graph may contain several edges of the same
original block.

We now restore the original blocks restricted to this graph and
give every edge weight one. Suppose that we have already found and
deleted $i<r$ spanning $d$-regular subgraphs. The remaining graph
is regular of degree $D_i=(4r-i)d$. The cut condition follows from
regularity, and \eqref{blocks} still holds since we have only
deleted edges. Moreover, $D_i/r\ge3d$ is sufficiently large and
\[
              \frac{1}{4r}\le\frac{d}{D_i}
                   =\frac{1}{4r-i}\le\frac{1}{2r}.
\]
We may therefore repeat Steps~1 and~2 with $D_i$ in place of $D$,
$s=r$ and $d'=d$. By the preceding estimates, both the new
subgraph and the remaining graph have spectral gap $\Omega(T^{-a})$.
Since $r$ is fixed, we can repeat this argument until we have all
$r$ subgraphs.
\end{proof}

\Needspace{8\baselineskip}
\section{A Hamiltonicity lemma for bipartite graphs}\label{sec:joining}

In \cref{sec:factors}, we found several regular bipartite graphs on
the same vertex set. To finish the proof of \cref{main}, it remains
to find a Hamilton cycle in each of them. We use the following lemma.

\Needspace{9\baselineskip}
\begin{lemma}\label{ham}
There is an absolute constant $d_0$ with the following property.
Fix an integer $d\ge d_0$ and a constant $\alpha>0$. Let $H$ be a
nonempty $d$-regular bipartite graph on $m\le e^T$ vertices with
girth $\omega(\ln T)$. If
\[
           |\partial_H S|\ge \frac{\alpha d}{T}|S|
           \qquad\text{for every }S\subseteq V(H)
                   \text{ with } |S|\le m/2,
\]
then $H$ has a Hamilton cycle for all sufficiently large $T$.
\end{lemma}

For example, taking $T=\ln m$, the lemma applies to graphs of
fixed degree and girth $\omega(\ln\ln m)$ in which every set of
at most half the vertices sends at least $\alpha d/\ln m$ edges
per vertex on average to its complement. Brada\v{c} and
Janzer~\cite[Corollary~1.4]{BJ} obtained a Hamiltonicity result
without a girth assumption, with a degree bound polynomial in
$\ln m$ and the inverse of the spectral gap.

We record the slightly more general form that we prove.
By Cheeger's inequality~\cite{Cheeger}, the cut condition in
\cref{ham} gives a spectral gap of at least $\alpha^2/(2T^2)$.
It suffices to assume that the simple random walk on $H$ has
spectral gap at least $\kappa/T^2$ for some fixed $\kappa>0$.
We can also replace $d$-regularity by the following condition.
For some fixed real $d\ge d_0$, we can give each edge a weight
between $1-d^{-1/40}$ and $1+d^{-1/40}$ so that the sum of the
weights at each vertex is $d$. The spectral gap here is always
that of the unweighted graph. In the regular case all weights are one.

\Needspace{7\baselineskip}
\subsection{Joining paths with prescribed ends}

Suppose that we have covered
the vertices of a bipartite graph by disjoint paths, each having one
end in each part. To obtain a Hamilton cycle, we would like to join
the right end of each path to the left end of the next one in some
cyclic ordering of the paths. The difficulty is that we have little
control over which two vertices are the ends of the same path.

Our main observation is that it suffices to prescribe the \emph{set}
of ends. We first find a small subgraph $\Gamma$ and choose some of
its vertices as the ends of the paths. We call these vertices
\emph{terminals}. The paths will cover all the vertices outside
$\Gamma$ and meet $\Gamma$ only at the terminals. We choose $\Gamma$
so that, however the paths pair the left and right terminals, we can
join them into one cycle using all the remaining vertices of $\Gamma$.

Throughout this section and the next, let $\tau=\lceil T^8\rceil$.
We say that a quantity is \emph{negligible} if it is $O(T^{-K})$ for
every fixed $K>0$. A set of vertices in a bipartite graph is
\emph{balanced} if it contains the same number of vertices from each
part.

Let $W$ be the set of vertices we wish to cover and let $A\subseteq W$
be the set of terminals. Suppose that our bipartite graph contains
two edge-disjoint matchings $M$ and $F$ covering precisely
$W\setminus A$ and $W$, respectively. In $M\cup F$, every vertex
in $A$ has degree one and every
other vertex has degree two. Thus, each component is a path or a
cycle. Moreover, each path starts and ends with an edge of $F$, so
it has odd length and its ends lie in opposite parts. The following
lemma, proved in \cref{sec:cover}, allows us to choose $F$ so that
there are no cycle components.

\Needspace{9\baselineskip}
\begin{lemma}[Path cover]\label{path-cover}
Let $G$ be a regular bipartite graph of fixed degree at least three
on a vertex set $W$, where $|W|\le e^T$. Suppose that $G$ has
spectral gap $\Omega(T^{-2})$. Let $A\subseteq W$ be a balanced set
of size at least $|W|\tau^{-8}$, and let $M$ be a matching between
the two parts of $G$ covering precisely $W\setminus A$, with
$M\cap E(G)=\varnothing$. If
\[
                 \frac{\girth(G\cup M)}{\ln T}\longrightarrow\infty,
\]
then, for all sufficiently large $T$, there is a perfect matching
$F$ in $G$ such that $M\cup F$ is a union of vertex-disjoint paths
covering $W$, each joining two vertices of $A$ in opposite parts.
\end{lemma}

\Needspace{6\baselineskip}
\subsection{Three regular spanning subgraphs}

\begin{proof}[Proof of \cref{ham} assuming \cref{path-cover}]
We prove the more general form stated above. We first find three
edge-disjoint regular spanning subgraphs
$H_1,H_2,H_3$ of $H$. We will use edges of all three graphs to
construct $\Gamma$. We will then find the matching $M$ in $H_2$
and the graph $G$ in $H_3$.

To apply \cref{factors}, divide each of the given edge weights by
two. For $d$ sufficiently large, the new weights lie in $[1/4,1]$
and sum to $d/2$ at every vertex. In particular, the cut condition
in \eqref{energy-and-cut} holds with $d/2$ in place of $D$. Let
$d_v$ denote the unweighted degree of $v$. Since $d_v\ge d/2$,
applying \eqref{rayleigh} to the unweighted graph gives, for every
$f\perp\mathbf1$,
\[
 \energy(f)\ge \tfrac14\sum_{xy\in E(H)}(f_x-f_y)^2
 \ge \frac{\kappa}{4T^2}\min_{z\in\mathbb R}\sum_v d_v(f_v-z)^2
 \ge \frac{\kappa d}{8T^2}\|f\|_2^2.
\]
Here $\energy(f)$ is computed with the new weights. We may therefore
apply \cref{factors} with $a=2$, $r=3$ and $g=\girth(H)-1$, taking
each edge as a block. We obtain $H_1,H_2,H_3$, each of degree
$D=\lfloor d/48\rfloor$ and spectral gap $\Omega(T^{-2})$.

For ease of notation, write $H$ for $H_1\cup H_2\cup H_3$ from now
on. Let $m=|H|$ and $\Delta=3D$. We choose $d_0$ sufficiently large
that $D\ge\max\{128,C_0\}$. Note that $m$ grows faster than any fixed
power of $T$. Indeed, a breadth-first search in $H$ from any vertex
gives at least $(\Delta-1)^j$ vertices at distance $j$ for
$j=\lfloor(\girth(H)-1)/2\rfloor$, and $j/\ln T\to\infty$.

\head{A mixing estimate}
We will use the following simple fact about random walks, both here
and in \cref{sec:cover}. Consider a regular bipartite graph with $N$
vertices in each part, where $N\le e^T$. Starting at any given vertex,
we take a step by choosing one of its neighbours uniformly at random.
We may use a different regular bipartite graph on the same two parts
at each step, and we may apply a permutation to the new part after
each step. Fix all the graphs and permutations in advance, and
suppose that every graph has spectral gap at least $c/T^2$ for some
constant $c>0$. After at least $\tau$ steps, the probability of being
at any given vertex in the final part is
\begin{equation}\label{mixing}
                         (1\pm\epsilon)/N,
\end{equation}
where $\epsilon$ is negligible.

Indeed, if $P$ is the transition matrix from the left part to the
right part in one of the graphs, then the full transition matrix is
$\left(\begin{smallmatrix}0&P\\P^{\mathsf T}&0\end{smallmatrix}\right)$.
Its second largest eigenvalue is the second singular value of $P$.
Thus, each step takes the uniform distribution on one part to the
uniform distribution on the other and reduces the Euclidean distance
from uniform by a factor of at most $1-c/T^2$. A permutation preserves
this distance. Since the initial distance is at most one, the error
at any one vertex is at most $(1-c/T^2)^\tau$. This proves
\eqref{mixing}, as $N(1-c/T^2)^\tau\le e^{T-cT^6}$.

\Needspace{6\baselineskip}
\subsection{A chain of switches}\label{switches}

We first describe the graph $\Gamma$ and show how to use it to join
the paths. Let
\[
     p=\lfloor m/\tau^8\rfloor,\qquad \ell=4\tau,\qquad
     u=\lceil\log_\Delta\tau\rceil.
\]
We will have $p$ terminals in each part. We choose $\ell$ large enough
to use \eqref{mixing} when embedding $\Gamma$. On the other hand,
$u=O(\ln T)$, so the girth of $H$ is greater than $24u$ for large $T$.

\head{A single switch}
We use a modification of the construction in the proof of
\cite[Lemma~4.3]{HMMP}. Start with a cycle of length $2\ell$, which
we call the \emph{base cycle}. Write $a_i$ and $b_i$ for its left
and right vertices, respectively, with indices taken modulo $\ell$.
Label the vertices so that the two perfect matchings of the cycle are
\[
       \{a_ib_i:i\in\mathbb Z/\ell\mathbb Z\}
       \quad\text{and}\quad
       \{a_ib_{i+1}:i\in\mathbb Z/\ell\mathbb Z\}.
\]
For every $i\notin\{0,1\}$, add a path from $b_i$ to $a_{i+1}$.
We call each such path a \emph{link}. All links here and below have
length $2\ell+1$, and we use new internal vertices for each of them.
We call the resulting graph a \emph{switch} and the four vertices
$a_1,a_2,b_0,b_1$ its \emph{ports}.

The useful property of a switch is that we can pair the two left
ports with the two right ports in either of the two possible ways by
two disjoint paths covering all its vertices. To see this, take all
the links and one of the two perfect matchings of the base cycle.
If we temporarily add the two missing links, following a link and
then a matching edge takes us from $b_i$ to $b_{i+1}$ for the first
matching and to $b_{i+2}$ for the second. In the first case we obtain
one cycle. Deleting the two added links leaves an $a_1b_1$-path and
an $a_2b_0$-path. In the second case, since $\ell$ is even, we obtain
two cycles, one for each parity of $i$. Deleting one added link from
each cycle leaves an $a_1b_0$-path and an $a_2b_1$-path.
See \cref{fig:switch}.

\begin{figure}[htbp]
\centering
\begin{tikzpicture}[x=1cm,y=1cm,font=\small]
  \foreach \which/\offset in {0/0,1/7.2}{
    \begin{scope}[xshift=\offset cm]
      \coordinate (a1) at (0,2);
      \coordinate (b1) at (5,2);
      \coordinate (b2) at (0,1);
      \coordinate (a0) at (5,1);
      \coordinate (a2) at (0,0);
      \coordinate (b3) at (1.65,0);
      \coordinate (a3) at (3.35,0);
      \coordinate (b0) at (5,0);
      \draw[gray!55,thin] (a1)--(b1)--(b0)--(a2)--cycle;
      \ifnum\which=0
        \draw[walk] (a1)--(b1) (a2)--(b2) (a3)--(b3) (a0)--(b0);
      \else
        \draw[walk] (a1)--(b2) (a2)--(b3) (a3)--(b0) (a0)--(b1);
      \fi
      \draw[link] (b2) to[out=10,in=110] (a3);
      \draw[link,preaction={draw=white,line width=4pt,solid}]
                   (b3) to[out=70,in=170] (a0);
      \foreach \v/\pos/\name in {a1/left/a_1,b2/left/b_2,a2/left/a_2,
                   b3/below/b_3,a3/below/a_3,b0/right/b_0,a0/right/a_0,b1/right/b_1}
        \node[point,label={\pos:$\name$}] at (\v) {};
      \ifnum\which=0
        \node at (2.5,2.45) {Matching $a_ib_i$};
      \else
        \node at (2.5,2.45) {Matching $a_ib_{i+1}$};
      \fi
    \end{scope}
  }
\end{tikzpicture}
\caption{The two path covers of a switch for $\ell=4$. In each
drawing we use the bold edges and the dashed links. The links have
disjoint interiors. The path from $a_1$ ends at $b_1$ on the left
and at $b_0$ on the right.}\label{fig:switch}
\end{figure}
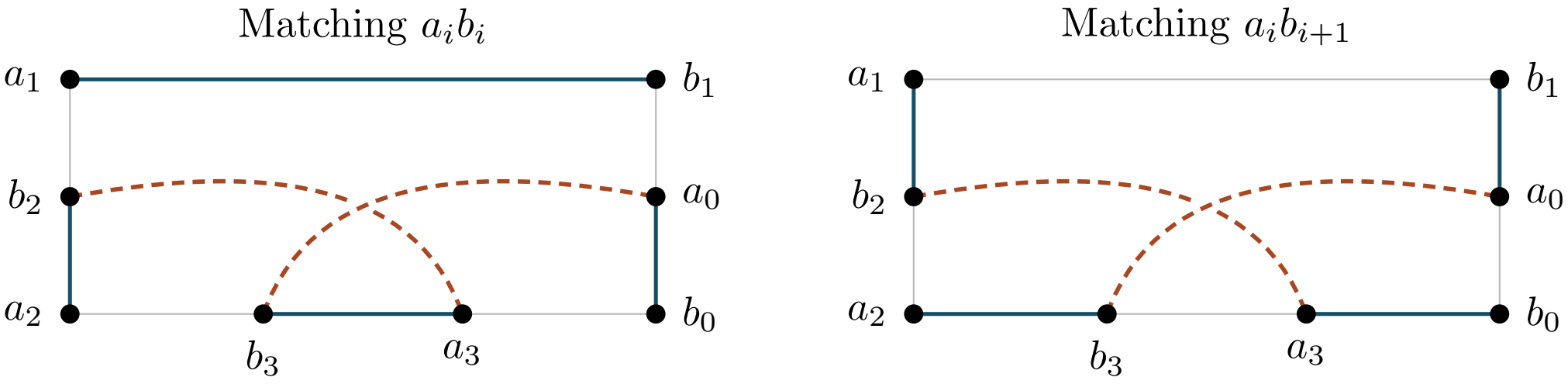

\head{Joining the paths}
Take $p-1$ vertex-disjoint switches in a row. For each pair of
consecutive switches, add a link from $b_1$ of the first to $a_1$
of the second. This gives the graph $\Gamma$. The ports that are
still free are our terminals. There are $2(p-1)-(p-2)=p$ of them
in each part. Since each switch has $O(\ell)$ links, we have
$|\Gamma|=O(p\ell^2)=O(m/\tau^6)$.

Suppose now that we are given $p$ vertex-disjoint paths pairing the
left terminals with the right terminals and meeting $\Gamma$ only
at their ends. Following the idea in the proof of
\cite[Proposition~3.7]{BMMP}, we use an Euler tour to decide which
of the two perfect matchings to take in each switch.

Form a directed multigraph with one vertex for each switch. Each
of the given paths and each link between consecutive switches gives
an arc from the switch containing its right end to the switch
containing its left end. We allow loops and parallel arcs. The links
between consecutive switches ensure that the underlying graph is
connected. Moreover, every vertex has indegree and outdegree two,
since each of the four ports belongs to exactly one of these paths
or links. Hence, the multigraph has a directed Euler tour.

At each switch, the tour pairs each incoming arc with the outgoing
arc that follows it. Choose the two paths through the switch that
give this pairing of its ports. Following the tour now gives a single
cycle. It contains all the given paths, all the links between
consecutive switches and every vertex of every switch, as desired.

\Needspace{6\baselineskip}
\subsection{Embedding the chain}

After finding $\Gamma$ in $H$, we will delete some of its vertices
from $H_2$ and $H_3$. To ensure that each remaining vertex loses at
most one neighbour in each graph, we require the following slightly
stronger property. For every $i\in\{1,2,3\}$, any path of length
at most $2u$ in $H_i$ joining two distinct vertices of $\Gamma$ must
be a single edge of $\Gamma$.

\head{Choosing a random map}
Colour the edges of each base cycle alternately with colours $1$
and $2$. Colour the edges of each link alternately with colours $3$
and $1$, starting and ending with colour $3$. We map each vertex of
$\Gamma$ to the corresponding part of $H$ and each edge of colour
$i$ to an edge of $H_i$. For now, we allow different vertices to
have the same image. Since the colouring is proper and the graphs
$H_i$ are edge-disjoint, the image of any path is a walk that never
immediately goes back along the edge just used.

Write $N=m/2$. Fix a sequence of $j\ge\tau$ colours and two vertices
in the appropriate parts of $H$. By \eqref{mixing}, the number of
walks between these two vertices with the prescribed colours is
$(1\pm\epsilon)D^j/N$, since at each step there are $D$ choices.
In particular, summing over the $N$ possible images of a fixed
vertex, the number of maps of a base cycle is
$(1\pm\epsilon)D^{2\ell}$.

Choose a map of each base cycle uniformly and independently. Once
these choices have been made, the images of the ends of every link
are fixed. For each link, independently choose a uniform walk of
the prescribed colours between its two end images.

It will be useful to describe the map in terms of independent random
variables, which we call \emph{seeds}. Each base cycle has one seed
giving its map. Each link also has one seed, which is a table with
an independent uniform choice of a walk for every possible pair of
end images. We use the entry given by the two end images. Thus, the
image of a vertex on a base cycle depends on just one seed. The image
of an internal vertex of a link depends on at most three seeds,
namely the seed of the link and those of the base cycles at its ends.

\head{The bad events}
For every pair $v,w$ with $\dist_\Gamma(v,w)\ge12u$, let
$\mathcal B_{v,w}$ be the event that their images are at distance at
most $2u$ in $H$. We will show that we can avoid all these events.
To estimate the probability of $\mathcal B_{v,w}$, we keep only one
or two paths in $\Gamma$ containing $v$ and $w$. The reason for
doing this is that the images of these paths can be compared with
ordinary random walks.

Mark $v$ and $w$. On each link with an internal mark, the marks
divide the link into at most three subpaths. Delete the edges and
internal vertices of a longest such subpath, breaking ties in any
fixed way. Each internal mark is now joined to exactly one end of
its link, which we call its \emph{anchor}. A mark on a base cycle
is its own anchor. Keep the paths from the two marks to their
anchors. If the anchors lie on the same base cycle, also keep a
shorter arc of this cycle joining them, possibly just one vertex.
Their union is then a single path containing both marks. Otherwise
we obtain two disjoint paths, one containing each mark. We allow a
path to consist of one vertex. See \cref{fig:anchors}.

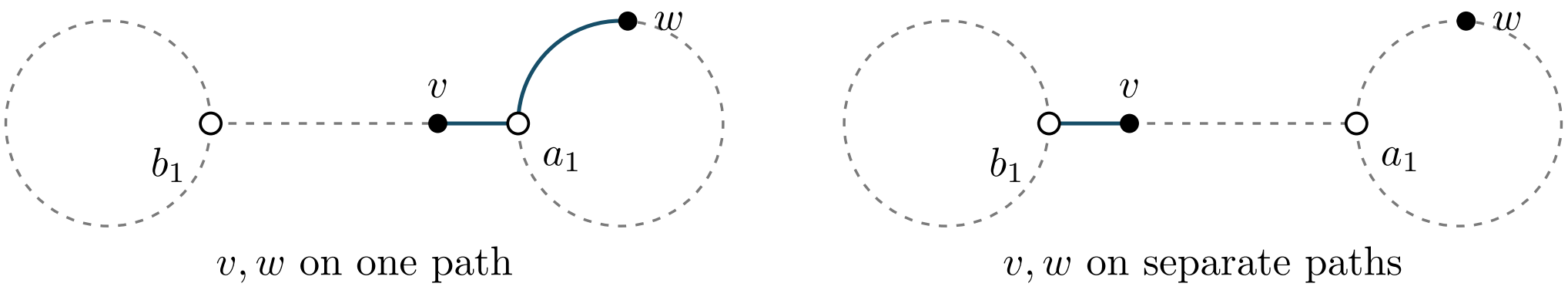
\begin{figure}[htbp]
\centering
\begin{tikzpicture}[font=\small,
  erased/.style={draw=black!52,line width=.65pt,dash pattern=on 2pt off 2.3pt},
  port/.style={circle,draw=black,fill=white,line width=.7pt,inner sep=1.8pt}]
  \foreach \side/\offset/\x in {0/0/2.83,1/7.2/1.57}{
    \begin{scope}[xshift=\offset cm]
      \coordinate (b) at (.88,0);
      \coordinate (a) at (3.52,0);
      \coordinate (v) at (\x,0);
      \draw[erased] (0,0) circle[radius=.88cm];
      \draw[erased] (a) arc[start angle=180,end angle=446,radius=.88cm];
      \path (a) arc[start angle=180,end angle=86,radius=.88cm] coordinate (w);
      \ifnum\side=0
        \draw[walk] (a) arc[start angle=180,end angle=86,radius=.88cm];
        \draw[erased] (b)--(v);
        \draw[walk] (v)--(a);
        \node at (2.2,-1.21) {$v,w$ on one path};
      \else
        \draw[erased] (a) arc[start angle=180,end angle=86,radius=.88cm];
        \draw[walk] (b)--(v);
        \draw[erased] (v)--(a);
        \node at (2.2,-1.21) {$v,w$ on separate paths};
      \fi
      \node[point,label=above:$v$] at (v) {};
      \node[point,label=right:$w$] at (w) {};
      \node[port,label=below left:$b_1$] at (b) {};
      \node[port,label=below right:$a_1$] at (a) {};
    \end{scope}
  }
\end{tikzpicture}
\caption{Keeping one or two paths. On the left, the anchor of $v$
is $a_1$, and we keep the shorter arc from $a_1$ to $w$. On the
right, the anchor of $v$ is $b_1$, and $w$ forms a path by itself.
In both cases the images of $v$ and $w$ depend on the seed of the
second base cycle.}\label{fig:anchors}
\end{figure}

\head{Comparison with random walks}
For each of the paths we kept, start at a uniformly chosen vertex
in the appropriate part of $H$ and at each step choose one of the
$D$ neighbours of the required colour uniformly at random. If
there are two paths, take the walks independently. We claim that the
probability of any prescribed images of the vertices of these paths
under the original map is at most $16$ times the corresponding
probability for these walks.

Indeed, first fix the maps of the base cycles. If we kept $h$ edges
of a link with an internal mark, the deleted subpath has length
$2\ell+1-h\ge(2\ell+1)/3\ge\tau$. By \eqref{mixing}, the probability
that the $h$ edges have the prescribed images is at most
\[
  \frac{(1+\epsilon)D^{2\ell+1-h}/N}
       {(1-\epsilon)D^{2\ell+1}/N}\le 2D^{-h}.
\]
The numerator bounds the number of ways to complete the map along
the deleted subpath. This estimate holds for any images of the two
ends of the link. We can therefore multiply the bounds for the
links and then average over the choices of the base cycles.

Similarly, if we kept an arc of length $h$ on a base cycle, the
rest of this cycle has length at least $\ell$. The probability that
the arc has the prescribed images is at most
\[
  \frac{(1+\epsilon)D^{2\ell-h}/N}
       {(1-\epsilon)D^{2\ell}}\le 2D^{-h}/N.
\]
This also holds for $h=0$, when we kept just one vertex of the
cycle. In all, we used at most two links and two base cycles, with
one base cycle for each path. If there are $q$ paths with $h$ edges
in total, multiplying these bounds gives at most $2^4N^{-q}D^{-h}$.
Since the probability for the independent walks is $N^{-q}D^{-h}$
for every admissible choice of images, this proves the claim.

We can now bound the probability of $\mathcal B_{v,w}$ by considering
the following two cases.

\smallskip
\noindent\textbf{Case 1.} \emph{The marks lie on different paths.}
In the two independent walks, the images of $v$ and $w$ are
independent and uniform in their respective parts, by regularity.
Since each vertex has $O(\Delta^{2u})$ vertices at distance at most
$2u$ from it, the comparison gives
\[
                 \Pr(\mathcal B_{v,w})=O(\Delta^{2u}/m).
\]

\smallskip
\noindent\textbf{Case 2.} \emph{The marks lie on the same path.}
Read the path in the direction in which $v$ comes before $w$. The
subpath from $v$ to $w$ has length at least $12u$. Expose the walk
up to the vertex $12u$ steps before $w$. The $D^{12u}$ ways of
taking the next $12u$ steps all have distinct endpoints. Indeed,
the walk never immediately retraces an edge, and the girth of $H$
is greater than $24u$. Thus, each continuation is a simple path,
and two distinct continuations with the same endpoint would give a
cycle of length at most $24u$. At most $O(\Delta^{2u})$ of the
endpoints can be within distance $2u$ of the image of $v$. Using
the comparison and $D\ge\Delta^{2/3}$, we obtain
\[
          \Pr(\mathcal B_{v,w})
          =O(\Delta^{2u}D^{-12u})\le\Delta^{-5u}.
\]

\head{Avoiding all bad events}
Fix a seed. The images of at most $O(\ell^2)$ vertices depend on
it, since each base cycle meets $O(\ell)$ links and each link has
length $O(\ell)$. Fix one such vertex $v$. In Case~1, we bound the
number of choices for $w$ by $|\Gamma|$. In Case~2, the anchors of
$v$ and $w$ lie on the same base cycle. Thus, the two images depend
on a common base cycle seed. As the image of $v$ uses at most three
seeds, this gives only $O(\ell^2)$ choices for $w$. Hence, the sum
of the probabilities of all bad events involving the fixed seed is
at most
\[
 O\left(\ell^2|\Gamma|\Delta^{2u}/m+\ell^4\Delta^{-5u}\right)
 =O(\tau^{-2}+\tau^{-1})=o(1),
\]
where we used $|\Gamma|/m=O(\tau^{-6})$ and
$\tau\le\Delta^u<\Delta\tau$.

We apply \cref{reverse} from \cref{sec:cover}, taking the seeds as
sites and the choices of all seeds as states. Whenever a bad event
occurs, we may choose new values for all the seeds on which it
depends. There are at most six such seeds. If they have $b$ possible
joint values, give each of the $b$ moves weight $1/b$. The total
outgoing weight for this event is one, and moves involving disjoint
sets of seeds commute.

Suppose that $r$ of the $b$ joint values give rise to the event.
At any state there are exactly $r$ incoming moves for this event,
one for each possible previous choice giving rise to it. The total
incoming weight is therefore $r/b$, the probability of the event.
By the preceding estimate, the total incoming weight at any fixed
site is $o(1)$. Thus, \cref{reverse} applies with $s=6$ and gives
a map avoiding all bad events.

\head{The short paths in the embedding}
We first check that this map is injective. Vertices at distance
at least $12u$ in $\Gamma$ have images at distance greater than
$2u$ in $H$. For two distinct vertices at distance less than $12u$,
the image of a shortest path between them is a simple path, by the
girth assumption. In particular, their images are also distinct.

Now let $P$ be a path in $H$ of length at most $2u$ joining two
distinct vertices of the embedded copy of $\Gamma$. Their preimages
are at distance less than $12u$ in $\Gamma$. The image of a shortest
path between them must be $P$, since otherwise $H$ would contain a
cycle of length less than $14u$. Thus, $P$ lies in the copy of
$\Gamma$. If $P$ lies in one $H_i$, all its edges have the same
colour, so the proper colouring implies that $P$ is a single edge.

\Needspace{7\baselineskip}
\subsection{Finding the two matchings}

Let $A$ be the terminals of the embedded graph $\Gamma$ and let
$B=V(\Gamma)\setminus A$. We shall find $M$ in $H_2-(A\cup B)$
and $G$ in $H_3-B$.

Both sets are balanced, since there are $p$ terminals in each part
and each base cycle and the interior of each link are balanced.
As $m/\tau^8\to\infty$, we have $|A|=2p\ge m\tau^{-8}$ for large $T$.

\head{Deleting vertices of the chain}
We consider the two graphs together. Let $(J,Z)$ be either
$(H_2,A\cup B)$ or $(H_3,B)$. By the short path property just
proved, no vertex of $J$ has two neighbours in $Z$, since these
would be joined by a path of length two in $J$. Thus, every vertex
outside $Z$ loses at most one neighbour, and each component of
$J[Z]$ is an isolated vertex or a single edge.

Furthermore, any two distinct components of $J[Z]$ are at distance
greater than $2u$ in $J$. Hence, their $(u-1)$-neighbourhoods are
disjoint and there is no edge between them. The $(u-1)$-neighbourhood
of any one component lies in a ball of radius $u$ about one of its
vertices. Such a ball induces a tree by the girth assumption. It
follows that $J[B_{u-1}(Z)]$ is a forest, where distances are taken
in $J$.

Let $f$ be a function of mean zero on $J-Z$ and extend it by zero
on $Z$. Write $U$ for the set of vertices outside $Z$ with a
neighbour in $Z$. Each of them has exactly one such neighbour.
Thus, the decrease in energy upon deleting $Z$ is precisely
$\sum_{v\in U} f_v^2$. Root each tree of the above forest and orient
its edges away from the root. As $B_{u-2}(U)\subseteq B_{u-1}(Z)$,
we may apply \eqref{local-energy} in $J$ with $p=1$ to obtain
\begin{align*}
 \energy_J(f)-\energy_{J-Z}(f)
 &=\|f\|_U^2\\
 &\le \frac{6}{D}\energy_J(f)+(4/D)^{u-2}\|f\|_2^2
 \le \tfrac1{10}\energy_J(f).
\end{align*}
For the last inequality, the spectral gap of $J$ gives
$D\|f\|_2^2=O(T^2\energy_J(f))$. Also, $D\ge128$ implies
$4/D\le\Delta^{-1/2}$, and hence
$T^2(4/D)^{u-2}=O_\Delta(T^{-2})$. In particular, $J-Z$ satisfies
the first inequality in \eqref{energy-and-cut} with $a=2$.

To check the cut condition, take $S\subseteq V(J-Z)$ with
$|S|\le |J-Z|/2$ and let $f=\mathbf1_S-|S|/|J-Z|$ on $J-Z$. Since
$f_v\ge1/2$ for every $v\in S$, each edge from $S$ to $Z$
contributes at least $1/4$ to the decrease in energy. Thus,
\[
 e_J(S,Z)\le 4\|f\|_U^2\le\tfrac49\energy_{J-Z}(f)
                         =\tfrac49|\partial_{J-Z}S|.
\]
Give all edges of $J-Z$ weight one. In $J$, the difference between
the sums of the left and right degrees in $S$ is $D\sigma(S)$.
In $J-Z$, the same difference equals $2W_S^+-W_S$. Each deleted
edge at $S$ changes this difference by one in absolute value, so
\[
       |D\sigma(S)-(2W_S^+-W_S)|\le e_J(S,Z)\le W_S/2.
\]
Since $J-Z$ is balanced, replacing $S$ by its complement changes
the sign of the expression inside the absolute value. This proves
the cut condition for every $S$.

\head{Completing the proof}
In $H_2-(A\cup B)$, let $X$ be any set of left vertices and let
$S=X\cup N(X)$. No edge directed from left to right leaves $S$.
The cut condition gives $D(|X|-|N(X)|)\le0$, so Hall's theorem
gives a perfect matching $M$. In $H_3-B$, apply \cref{factors}
with unit weights, singleton blocks, $r=1$, $a=2$ and
$g=\girth(H)-1$. We obtain a regular spanning subgraph $G$ of degree
$\lfloor D/8\rfloor\ge3$ and spectral gap $\Omega(T^{-2})$.

Put $W=V(H)\setminus B$. Then $G$ spans $W$ and $M$ covers precisely
$W\setminus A$. They are edge-disjoint and avoid $E(\Gamma)$, since
$M$ misses $\Gamma$ and every $H_3$-edge of $\Gamma$ lies on a link
in $B$. Also, $G\cup M\subseteq H$ and $|A|\ge |W|\tau^{-8}$.

By \cref{path-cover}, some perfect matching $F$ of $G$ makes
$M\cup F$ a union of $p$ disjoint paths covering $W$ and pairing
left terminals with right terminals. These paths meet $\Gamma$
only at their ends. The Euler tour argument in \cref{switches}
joins them through $\Gamma$ into a Hamilton cycle of $H$.
\end{proof}

\Needspace{8\baselineskip}
\section{Finding the path cover}\label{sec:cover}

Recall that in \cref{path-cover} we are given a matching $M$ and
wish to find a perfect matching $F$ of $G$ such that $M\cup F$
contains no cycle. To break a cycle in $M\cup F$ we could simply
delete one of its edges in $F$, but this would leave two vertices
uncovered. Suppose instead that we can find a cycle in $G$ through
this edge which alternates between edges in $F$ and edges outside
$F$. Exchanging the two sets of edges on this cycle removes the
given edge and leaves us with a perfect matching of $G$.

The difficulty is that this change may create new cycles in the
union with $M$. To deal with this, we count the ways of passing
from one perfect matching to another. We first prove the counting
lemma used both here and in \cref{sec:joining}.

\Needspace{6\baselineskip}
\subsection{A lemma on local changes}

Consider a finite nonempty set of states and a finite set of sites.
In our application the states are the perfect matchings of $G$ and
the sites are the vertices in one part of $G$. A move changes one
state into another. Formally, we have a finite list of moves, each
of which is a function defined on a subset of the states. Each move
has a fixed nonnegative weight and a fixed nonempty set of sites
called its \emph{support}. We say that the move \emph{touches} each
site in its support.

We form a directed graph on the states. For each move and each
state at which it is defined, draw an arc from that state to the
resulting state and label it with the move. The arc has the weight
of the move. We allow loops and parallel arcs. We say that disjoint
moves \emph{commute} if any two consecutive moves with disjoint
supports can be made in the opposite order with the same result.

\Needspace{9\baselineskip}
\begin{lemma}[Local changes]\label{reverse}
Suppose that disjoint moves commute and that each move touches at
most $s$ sites, where $s$ is a positive integer. Call each state
either good or bad. Suppose further that the following hold.
\begin{enumerate}[label=\textup{(\roman*)},nosep]
\item At each bad state there is a site $v$ such that the outgoing
arcs whose moves touch $v$ have total weight at least one.
\item At each state and for each site $v$, the incoming arcs whose
moves touch $v$ have total weight at most $1/(8s)$.
\end{enumerate}
Then there is a good state.
\end{lemma}

\begin{proof}
Suppose to the contrary that every state is bad. For each state,
fix a site as in \textup{(i)}. Let $n$ be the number of sites, so
$n\ge1$. Consider all walks of length $n$ in the directed graph
which at each step use a move touching the site fixed at the current
state. The weight of a walk is the product of the weights of its
arcs. By \textup{(i)}, the total weight of all such walks starting
at any given state is at least one. We shall show that the total
weight of those ending at any given state is less than one.

The point is that when we trace a walk backwards, the last state
alone need not tell us which site to use in \textup{(ii)}. We
therefore reorder some of the moves. As in the witness directed
acyclic graphs of~\cite[Section~3]{HIK}, we preserve the order of
any two moves that touch a common site.

\head{Recording a walk}
Call a move in the walk \emph{free} if no later move touches any
site in its support. The free moves have pairwise disjoint supports.
Since disjoint moves commute, any free move can be moved to the end
of the walk by successive interchanges.

Fix an ordering of the sites and initially declare all of them
active. As long as some move remains, take the first active site $v$
and do the following.
\begin{itemize}
\item If no free move touches $v$, write down $0$ and make $v$ inactive.
\item Otherwise, write down $1$ and move the unique free move
touching $v$ to the end. Record the last arc of the resulting walk,
including its label, and delete it. Make every site touched by this
move active.
\end{itemize}
Throughout the procedure each free move touches an active site.
Indeed, writing a zero preserves this property, and a move that
becomes free upon a deletion must share a site with the deleted
move. Since the last move of any nonempty walk is free, we can
continue until we have deleted all $n$ moves.

We write down exactly $n$ ones. Each time we write down a one,
at most $s-1$ inactive sites become active, since $v$ was already
active. Thus we write down at most $n+(s-1)n=sn$ zeros. Add zeros
at the end to obtain a binary string of length $(s+1)n$.

\head{Recovering the walk}
The recorded arcs, taken in reverse order, form a walk with the
same initial and final states as the original walk. To recover the
original first move, look at the site fixed at the initial state.
The first move touching this site in the reordered walk must be
the original first move, since two moves touching this site never
change their relative order. Apply this move at the initial state
and remove its label from the list. Repeating the argument at the
new state recovers the whole walk.

\head{Counting the walks}
Fix a final state and a binary string. Read the string from left to
right, following the recorded arcs backwards whenever we read a one.
The preceding bits and arcs determine the active sites, and hence
the site $v$ being tested. By \textup{(ii)}, the total weight of
the possible incoming arcs at this step is at most $1/(8s)$.
Since reordering the moves preserves their product of weights, the
total weight of all the walks ending at our fixed state is at most
\[
   \binom{(s+1)n}{n}\left(\frac{1}{8s}\right)^n
   \le \left(\frac{e(s+1)}{8s}\right)^n<1.
\]
Summing over the final states contradicts the lower bound obtained
by summing over the initial states.
\end{proof}

\Needspace{6\baselineskip}
\subsection{Forbidden segments of alternating paths and cycles}

We now work under the assumptions of \cref{path-cover}. Write $X$
and $Y$ for the two parts of $G$, where $|X|=|Y|=N$, and let
$\Delta\ge3$ be the common degree. By Hall's theorem, $G$ has a
perfect matching. We will apply \cref{reverse} to its perfect
matchings, taking $X$ as the set of sites. A cycle of $M\cup F$
may be very long. To bound the number of sites touched by one
move, we first show that it suffices to consider certain segments
of such cycles.

\head{Alternating walks}
Let $J$ be any matching between $X$ and $Y$. Starting at a vertex
$x\in X$, choose a neighbour $y$ of $x$ in $G$ uniformly at random
and then follow the edge of $J$ at $y$ back to $X$. This gives one
step of the walk
\[
   x\xrightarrow{\ G\ }y\xrightarrow{\ J\ }x'.
\]
If $y$ is uncovered by $J$, the walk stops. We also use the
backward walk, in which we first follow $J$ from $X$ to $Y$ and
then choose a neighbour in $G$ uniformly at random. Again the walk
stops if the required edge of $J$ is missing. In either direction,
the probability of following any prescribed sequence of $j$
complete steps is $\Delta^{-j}$.

If $J$ covers both parts, following $J$ simply relabels each
vertex of $Y$ by its partner in $X$. By \eqref{mixing}, after at
least $\tau$ steps the probability of ending at any given vertex
of $X$ is $(1\pm\epsilon)/N$. The same holds for the backward walk
since its transition matrix is the transpose of that of the forward
walk. Here the pairs of $J$ need not be edges of $G\cup M$.

\head{The segments we forbid}
For now, take $J=M$. Put
\[
   L=\tau^{10}\qquad\text{and}\qquad
   b=\left\lfloor\frac{\girth(G\cup M)}{32}\right\rfloor.
\]
In particular, $\ln T=o(b)$. Call two vertices \emph{close} if
their distance in $G$ is at most $4b$. A vertex is close to itself.
Consider an alternating walk of $q$ steps
\[
   P=x_1y_1x_2y_2\cdots x_qy_qx_{q+1},\qquad
   x_i y_i\in E(G),\quad y_i x_{i+1}\in M\quad(1\le i\le q).
\]
\Needspace{5\baselineskip}
We call $P$ a \emph{forbidden segment} if $1\le q\le L$ and the
following conditions hold.
\begin{enumerate}[label=\textup{(\roman*)},nosep]
\item All the vertices of $P$ are distinct, except that we allow
$x_{q+1}=x_1$.
\item No two of $x_1,\ldots,x_q$ are close.
\item If $q<L$, then $x_{q+1}$ is close to $x_1$.
\end{enumerate}
We call $x_1,\ldots,x_q$ the \emph{roots} of $P$ and write
$R(P)=\{x_1,\ldots,x_q\}$ and $q(P)=q$. A segment $P$ occurs in
a perfect matching $F$ if $x_i y_i\in F$ for all $1\le i\le q$.

If $M\cup F$ contains a cycle, then some forbidden segment occurs
in $F$. Indeed, go around the cycle so that we traverse the edges
of $F$ from $X$ to $Y$. Choose a shortest segment of positive
length between two close vertices of $X$, allowing one full turn
around the cycle. By minimality, no two vertices of $X$ before the
last vertex of this segment are close. If the segment has more
than $L$ steps, keep only its first $L$ steps. In either case we
obtain a forbidden segment. A forbidden segment may also occur on
a path, which causes no difficulty.

In the backward count, prescribing the partner of a root will
give a factor of about $1/\Delta$. We therefore need the following
bound on the number of forbidden segments through a fixed root,
weighted according to their lengths.

\Needspace{7\baselineskip}
\begin{lemma}\label{lem:segment-count}
The quantity
\begin{equation}\label{flaw-sum}
   \delta=\max_{x\in X}\sum_{P:\,x\in R(P)}\Delta^{-q(P)}
\end{equation}
is negligible, where the sum is over all forbidden segments with
$x$ as a root.
\end{lemma}

\begin{proof}
Fix $x\in X$, $1\le q\le L$ and $1\le i\le q$. To count the
segments with $q(P)=q$ and $x_i=x$, run two independent walks
from $x$, one backwards for $i-1$ steps and the other forwards
for $q-i+1$ steps, both with $J=M$. Each such segment occurs
with probability $\Delta^{-q}$. Thus the sum of $\Delta^{-q}$
over these segments is the probability that the walks together
form a forbidden segment. We bound this probability by
considering the longer of the two walks.

\head{Case 1. $q=L$}
The longer walk must complete at least $L/2$ steps. Since $A$ is
balanced, we may extend $M$ to a perfect matching between $X$ and
$Y$ by pairing the vertices of $A\cap X$ with those of $A\cap Y$
arbitrarily. Run the walk with this extended matching. From any
starting vertex, the probability of being in $A\cap X$ after
$\tau$ steps is at least
\[
   (1-\epsilon)\frac{|A\cap X|}{N}
   =(1-\epsilon)\frac{|A|}{|W|}
   \ge \frac{1}{2\tau^8}.
\]
In the forward direction, a visit to $A\cap X$ after a step
means that the walk has just used an added pair. In the backward
direction, the walk must use an added pair at the next step.
Thus, to complete $L/2$ steps using only $M$, the walk must miss
$A\cap X$ at the end of each of the first $\lfloor L/(3\tau)\rfloor$
blocks of $\tau$ steps. Conditioning successively on the starting
vertex of each block, we see that the probability is at most
\[
   \left(1-\frac{1}{2\tau^8}\right)^{\lfloor L/(3\tau)\rfloor}
   \le \exp(-\Omega(\tau)).
\]

\head{Case 2. $q<L$}
There is a path of length at most $4b$ in $G$ joining the ends of
$P$. If the ends coincide, $P$ itself is a cycle. Otherwise $P$
and this path are distinct paths with the same ends, since $P$
contains an edge of $M$. Their union therefore contains a cycle.
In either case,
\[
   2q+4b\ge\girth(G\cup M)\ge32b.
\]
It follows that the longer walk has at least $q/2\ge7b$ steps.
Expose both walks except for the last $6b$ steps of the longer
one. Its endpoint must lie within distance $4b$ in $G$ of the
endpoint of the other walk, so there are at most $2\Delta^{4b}$
choices for it. For each choice, the last $6b$ steps form a path
of $12b$ edges between two given vertices in $G\cup M$. Two
distinct such paths would give a cycle of length at most $24b$,
contrary to the girth assumption. Hence the probability is at most
\[
   2\Delta^{4b}\Delta^{-6b}=2\Delta^{-2b}.
\]

There are at most $L^2$ choices for $q$ and $i$. Since $L$ is
polynomial in $T$ and $b/\ln T\to\infty$, both bounds remain
negligible after summing over all these choices.
\end{proof}

\Needspace{6\baselineskip}
\subsection{Exchanging edges on disjoint alternating cycles}

Fix a perfect matching $F$ of $G$ and write $F(x)$ for the
partner of $x\in X$. We now take $J=F$ in the alternating walk.
Following the idea of~\cite[proof of Lemma~2.6 and \S3.2]{GJ},
form a directed graph on $X$ by drawing an arc from $x$ to $x'$
whenever $xF(x')\in E(G)$. Each vertex has $\Delta$ outgoing
arcs, exactly one of which is a loop. A step of the alternating
walk chooses one of these arcs uniformly at random. We call a
step along a loop a \emph{stay} and any other step a \emph{jump}.

Suppose that $v_1v_2\cdots v_rv_1$ is a directed cycle of jumps
with $v_1,\ldots,v_r$ distinct. Put $w_i=F(v_i)$, with subscripts
taken modulo $r$. The edges $v_iw_i$ and $v_iw_{i+1}$ form an
alternating cycle in $G$. Replacing $v_iw_i$ by $v_iw_{i+1}$ for
every $i$ gives another perfect matching $F'$. We may make this
exchange simultaneously on any collection of vertex-disjoint
directed cycles.

\begin{figure}[htbp]
\centering
\begin{tikzpicture}[x=1cm,y=1cm,font=\small]
  \foreach \rev/\offset in {0/0,1/7.1}{
    \begin{scope}[xshift=\offset cm]
      \foreach \j in {0,1,2}{
        \coordinate (x\j) at (1.85*\j,1.45);
        \coordinate (y\j) at (1.85*\j,0);
      }
      \ifnum\rev=0
        \node at (1.85,2.52) {Walk using $F$};
        \tikzset{tour/.style={-{Stealth[length=6pt,width=5pt]},shorten >=2pt,shorten <=1.7pt}}
      \else
        \node at (1.85,2.52) {Reverse walk using $F'$};
        \tikzset{tour/.style={{Stealth[length=6pt,width=5pt]}-,shorten >=1.7pt,shorten <=2pt}}
      \fi
      \foreach \j in {0,1,2}{\draw[walk,tour] (y\j)--(x\j);}
      \draw[link,tour] (x0)--(y1);
      \draw[link,tour] (x1)--(y2);
      \draw[link,tour] (-.88,.69)--(y0);
      \draw[link,tour] (x2)--++(.88,-.69);
      \foreach \j/\i in {0/{i-1},1/{i},2/{i+1}}{
        \node[point,label=above:$v_{\i}$] at (x\j) {};
        \node[point,label=below:$w_{\i}$] at (y\j) {};
      }
      \node at (-1.14,.85) {$\cdots$};
      \node at (4.84,.6) {$\cdots$};
    \end{scope}
  }
\end{tikzpicture}
\caption{An exchange and its inverse. The solid edges belong to $F$ and
the dashed edges belong to $F'$. On the left, $v_i$ takes the
partner $w_{i+1}$ of $v_{i+1}$. On the right, $v_i$ gets back its
old partner $w_i$ from $v_{i-1}$.}\label{fig:jumps}
\end{figure}
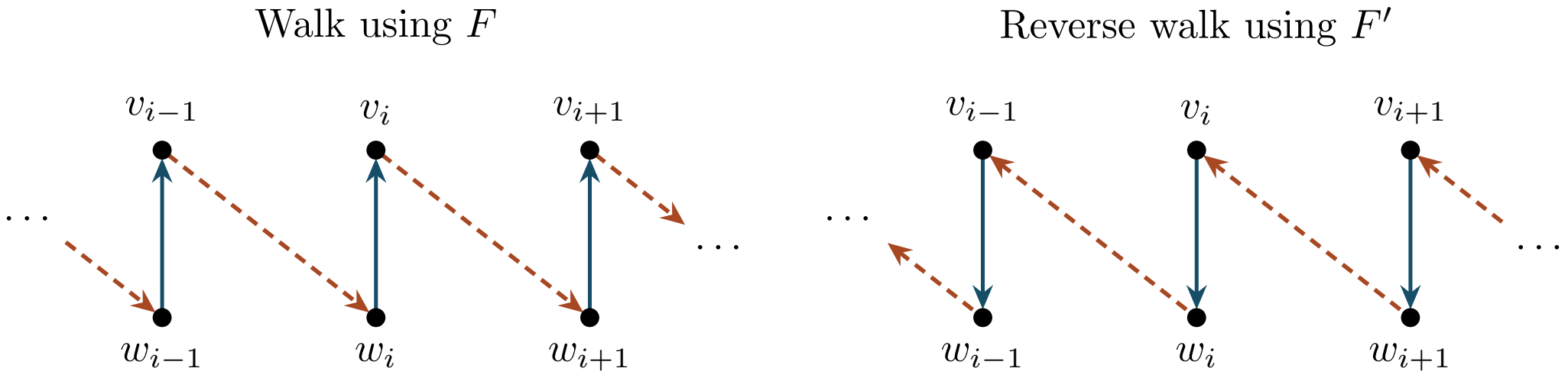

\head{Choosing a cycle through a root}
Let $P$ be a forbidden segment occurring in $F$. At each root
$x$ of $P$ we either keep its partner or exchange edges along a
directed cycle through $x$. We require the cycles to be
pairwise disjoint and to avoid all roots whose partners we leave
unchanged. To count these choices in both directions, we give
them weights so that each of the $\Delta$ possible partners of
$x$ receives about the same total weight.

Put $t=3\tau$. We first allow a larger set of choices at $x$.
\begin{itemize}
\item We may leave $x$ unchanged, with weight $1/\Delta$. We
call this the \emph{idle choice}. It uses only $x$ and proposes
the partner $F(x)$.
\item We may take any closed walk of $t$ steps starting at $x$
whose first step is a jump. Each such walk has weight
$N\Delta^{-t}$. It uses the vertices it visits in $X$ and
proposes the partner $F(x')$ if its first jump is $x\to x'$.
\end{itemize}
For each given neighbour of $x$ in $G$, the total weight of
the choices proposing this neighbour is
\begin{equation}\label{partner-cost}
   (1\pm\epsilon)/\Delta.
\end{equation}
Indeed, the idle choice accounts for $F(x)$. For any other
neighbour the first jump is uniquely determined. By
\eqref{mixing}, the probability of returning to $x$ in the
remaining $t-1$ steps is $(1\pm\epsilon)/N$. Thus the required
weight is $N\cdot\Delta^{-1}\cdot(1\pm\epsilon)/N$, as claimed.
The idle choice is important here. Without it we would lose a
factor of about $1-1/\Delta$ at every root.

Delete the stays from a closed walk. If the remaining jumps form
a simple directed cycle, we keep the cycle and give it the total
weight of the walks giving rise to it. A fixed cycle of $r$ jumps
through $x$, where $2\le r\le t$, has weight
\[
   N\binom{t-1}{r-1}\Delta^{-t}.
\]
Indeed, the first step is a jump and we may choose the other
$r-1$ jump times arbitrarily among the remaining $t-1$ steps.
In particular, the weight depends only on the length of the cycle.
This will allow us to reverse an exchange and to choose a different
root on its cycle when counting incoming moves.

\Needspace{7\baselineskip}
\begin{lemma}\label{lem:disjoint-switches}
Let $P$ be a forbidden segment occurring in $F$. At each root of
$P$, take either the idle choice or a simple directed cycle of
at most $t$ jumps through that root. Require the sets of vertices
used by the different choices to be pairwise disjoint. If each
tuple of choices has weight equal to the product of their weights,
then the total weight of these tuples is $1+o(1)$.
\end{lemma}

\begin{proof}
Write $q=q(P)$. If we allow all the closed walks above and make
the choices independently at the $q$ roots, then by
\eqref{partner-cost} the total weight is
$(1\pm\epsilon)^q=1+o(1)$, since $q\le L$ and $\epsilon$ is
negligible. We show that the tuples which we have to discard
have total weight $o(1)$.

For $v,w\in X$, let $p_j(v,w)$ be the probability that a walk of
$j$ steps from $v$ ends at $w$ and makes at least one jump. Here
we impose no restriction on the first step. We claim that
\begin{align*}
   p_j(v,w)&\le 2/N &&\text{if }j\ge\tau,\\
   p_j(v,w)&\le \eta:=(\Delta-1)^{-b}
      &&\text{if }v=w\text{ or }\dist_G(v,w)>2b.
\end{align*}
The first inequality follows from \eqref{mixing}. For the second,
condition on the times at which the walk jumps. At each such time
there are $\Delta-1$ equally likely choices, since the probability
of a stay at every vertex is $1/\Delta$. After deleting the stays,
the jumps correspond to a walk in $G$ alternating between edges
outside $F$ and edges of $F$. In particular, this walk never
immediately retraces an edge. A return to $v$ using at least
one jump therefore contains a cycle. Also, each jump traverses
only two edges of $G$. It follows that in either case of the
second inequality we need at least $b$ jumps. Once all but the
last $b$ jumps are exposed, there is at most one way to reach
$w$ with the remaining jumps. Indeed, two different paths of
length $2b$ with the same ends would contradict the girth bound.
This proves the second inequality.

\head{Two choices meet}
Suppose two choices use a common vertex $v$. Their roots are at
distance greater than $4b$ in $G$, so one of the roots, say $x$,
has $\dist_G(x,v)>2b$. Fix the other choice and a time at which
it visits $v$, using time zero for an idle choice. For any given
time $i$, the total weight of the closed walks from $x$ visiting
$v$ at time $i$ is at most
\[
   Np_i(x,v)p_{t-i}(v,x)\le 2\eta.
\]
Indeed, both parts of the walk must make a jump, and at least one
part has length at least $\tau$.

\head{A walk fails to give a simple cycle}
Suppose that after deleting the stays, a closed walk from $x$ does
not give a simple directed cycle. Then there are two visits to a
vertex $v$ such that the part between them and the closed walk
left after deleting this part both contain a jump. Fix the two
times and let $j$ be their difference. The remaining walk determines
$v$, since we know where to reinsert the deleted part. Hence the total
weight of such walks is at most
\[
   Np_{t-j}(x,x)\max_{v\in X}p_j(v,v)\le 2\eta.
\]
Again, at least one of $j$ and $t-j$ is at least $\tau$.

There are $O(L^2t^2)$ ways to choose the roots and the times in
these two cases. At each root where we sum over all choices the
total weight is at most $1+\epsilon$. Thus the total weight
discarded is at most
\[
   O(L^2t^2\eta)(1+\epsilon)^L=o(1),
\]
since $\Delta\ge3$, $b/\ln T\to\infty$ and both $L$ and $t$
are polynomial in $T$.
\end{proof}

\Needspace{6\baselineskip}
\subsection{Counting the ways to obtain a given matching}

\begin{proof}[Proof of \cref{path-cover}]
Call a perfect matching $F$ of $G$ bad if some forbidden segment
occurs in $F$. For each such segment $P$ and each tuple of
choices in \cref{lem:disjoint-switches}, exchange edges on all the
chosen cycles. This defines a move of weight twice the product
of the weights of the choices. Its support consists of all the
vertices of $X$ used by these choices, including the idle roots.
In particular, each move touches at most $Lt$ sites.

A move is specified by $P$ and the cycles and idle choices at
its roots. To check whether the move can be made, it suffices
to know the partners of the vertices in its support. These
determine whether $P$ occurs and whether every prescribed jump
is possible. The move simply permutes these partners, so disjoint
moves commute. Moreover, for a fixed $P$ occurring in $F$, every
one of the corresponding moves touches its first root. By
\cref{lem:disjoint-switches} their total weight is $2(1+o(1))\ge1$.
This proves \textup{(i)} of \cref{reverse}.

\head{Counting incoming moves}
Fix a perfect matching $F'$ and a vertex $z\in X$. We count
the moves that touch $z$ and take some $F$ to $F'$. Let
$\sigma$ send each vertex on a chosen cycle to its successor
and fix the remaining vertices of $X$. Since $F'=F\circ\sigma$,
we have
\[
   F'(\sigma^{-1}(v))=F(v)\qquad\text{for every }v\in X.
\]
Thus each chosen cycle can be traversed in the opposite direction
in the directed graph defined by $F'$, and exchanging edges on the
reversed cycles recovers $F$ (see \cref{fig:jumps}). The weights
are unchanged. Hence $P$ and the reversed choices at its roots
determine the incoming move, even though $P$ need not occur in $F'$.

Exactly one choice uses $z$. We count this choice first by
taking $z$ as its root and reversing the cycle if it is not idle.
By \eqref{partner-cost}, summed over all neighbours of $z$, the
total weight of these choices is at most $1+\epsilon$. There are
at most $t$ ways to choose the original root $x$ on the cycle,
and only one way if the choice is idle.

Now fix a forbidden segment $P$ with $x\in R(P)$. We ignore the
restriction on the old partner of $x$. At every other root $x_i$,
the reverse choice must give $x_i$ its partner $y_i$ prescribed
by $P$. By \eqref{partner-cost}, these choices have total weight
at most $(1+\epsilon)/\Delta$ at each such root. Dropping the
disjointness requirement can only increase the sum. Including the
factor of two in the weight of a move, we obtain the upper bound
\[
   2t(1+\epsilon)\max_{x\in X}
   \sum_{P:\,x\in R(P)}
      \left(\frac{1+\epsilon}{\Delta}\right)^{q(P)-1}
   \le 2t\Delta(1+\epsilon)^L\delta
\]
on the incoming weight at $z$, where $\delta$ is given by
\eqref{flaw-sum}. By \cref{lem:segment-count} this is negligible,
and in particular it is at most $1/(8Lt)$ for sufficiently large
$T$. This proves \textup{(ii)} of \cref{reverse} with $s=Lt$.

We conclude that some perfect matching $F$ contains no forbidden
segment. Thus $M\cup F$ is acyclic. Every vertex of $A$ has
degree one in $M\cup F$ and every other vertex has degree two.
Hence its components are paths covering $W$ with all ends in $A$.
Each path starts and ends with an edge of $F$, so it has odd
length and joins vertices in opposite parts, as required.
\end{proof}

\Needspace{15\baselineskip}
\section{Concluding remarks}\label{sec:concluding}

Our method also gives the following refinement of \cref{main} for
large $k$. For every $\varepsilon>0$, all integers
$k\ge k_0(\varepsilon)$ and all $n\ge n_0(k,\varepsilon)$, we have
\[
    (2-\varepsilon)k^2n\ln\ln n
    \le f_k(n)\le
    (2+\varepsilon)k^2n\ln\ln n.
\]

We leave open the question of the leading constant in Erd\H{o}s's
original problem.

\begin{probelms}\label{prob:two-cycles}
Is there a constant $c$ such that
\[
                  f_2(n)=(c+o(1))n\ln\ln n
\]
as $n\to\infty$? If so, determine $c$.
\end{probelms}

\Needspace{10\baselineskip}
\appendix
\section{Choosing blocks and marked edges}\label{app:reserve}

We prove \cref{reserve} here. Recall that we want to set aside some
blocks and mark at most one edge from each of them. The difficulty
is to control two sums for all functions on the vertices at the
same time. We use two copies of the graph, one for each sum.

We first give the finite form of Bownik's theorem that we need.
Throughout this appendix, $\|\,\cdot\,\|$ denotes the operator norm.

\begin{lemma}\label{lem:selector}
Let $\mathcal L_1,\ldots,\mathcal L_m$ be finite lists of positive
semidefinite matrices of the same size, each containing the zero
matrix. For each $i$, let $X_i$ be chosen from $\mathcal L_i$
according to a given probability distribution. Suppose that
\[
       \sum_{i=1}^m \E X_i=I
       \quad\text{and}\quad
       \operatorname{tr}(X)\le\delta<1
                \quad\text{for every matrix $X$ in the lists}.
\]
Then we can choose $A_i\in\mathcal L_i$ for each $i$ such that
\[
             \left\|\sum_{i=1}^m A_i-I\right\|\le C\sqrt{\delta}
\]
for an absolute constant $C$.
\end{lemma}

\begin{proof}
We use Bownik's theorem~\cite[Theorem~5.3 and Remarks~5.4--5.5]{Bownik}.
First suppose that all probabilities are multiples of $2^{-j}$ for
some positive integer $j$. Replace each matrix of probability $p$
by $2^jp$ copies. Each list now has $2^j$ entries, all equally likely.
Multiply every entry by $2^{-j}$. The sum of all entries is $I$ and
each entry has trace at most $2^{-j}\delta$.

In the first round, pair the entries within each list and split
them into two classes, placing one member of each pair in each class.
In each subsequent round, pair entries from the same list within
each current class and split the class in two in the same way.
After $j$ rounds, each class contains exactly one entry from each
list. Since $2^j(2^{-j}\delta)<1$, Bownik's theorem allows us to
make these choices so that, in every final class, $2^j$ times the
sum of its entries differs from $I$ in norm by at most
$C\sqrt{\delta}$. Any such class gives the desired choice of the
original matrices.

For arbitrary probabilities, round each of them down to the nearest
multiple of $2^{-j}$ and give the remaining probability in each list
to the zero matrix. The sum $T_j$ of the new expectations satisfies
$T_j\le I$ and tends to $I$ as $j\to\infty$. Bownik's theorem
applies to a sum bounded above by $I$ and gives the same estimate
with $T_j$ in place of $I$. There are only finitely many ways of
choosing one matrix from each original list. Some choice therefore
occurs for infinitely many $j$, and taking the limit proves the
lemma.
\end{proof}

\begin{proof}[Proof of \cref{reserve}]
For each block, set it aside with probability $1/8$. If we set it
aside, mark one of its edges, giving edge $e$ probability
$\theta w_e$, and leave the block unmarked with the remaining
probability. This is possible since the sum of these probabilities
over the edges of a block is at most $\theta s\le1/2$.

Take two disjoint copies of $J$. For functions $f_1,f_2$ on the
two copies, let
\[
        \mathcal D(f_1,f_2)=\energy(f_1)+\energy(f_2).
\]
In each connected component of each copy, fix one vertex and
require its value to be zero. This imposes no restriction on the
edge differences, since we can subtract a constant on each
component. On the resulting space $\mathcal D$ is the square of a
norm coming from an inner product. In an orthonormal basis for this
inner product, $\mathcal D$ has matrix $I$.

For an edge $xy$ in either copy, the square of the difference
between the values at $x$ and $y$ is a quadratic form of rank one.
By \eqref{edge-cost}, it is at most $32/D$ times $\mathcal D$.
Thus its matrix has trace at most $32/D$, since it has only one
nonzero eigenvalue.

We use one list in \cref{lem:selector} for each block. An entry in
the list is the matrix of the sum of the following contributions,
with probabilities given by the random choice above.
\begin{itemize}
\item In the first copy, include the marked edge, if any, with
      weight $8/\theta$.
\item In the second copy, if the block is set aside, include all
      its edges, giving each edge $e$ weight $8w_e$.
\end{itemize}
If the block is not set aside, the entry is zero. In the first
copy, an edge $e$ receives expected weight
$(\theta w_e/8)(8/\theta)=w_e$, and in the second copy its expected
weight is $(1/8)8w_e=w_e$. Hence the expected matrices sum to $I$.
The total edge weight of any one choice is at most
$8(\theta^{-1}+s)\le40s$, so its trace is at most $1280s/D$.

For $D/s$ sufficiently large, \cref{lem:selector} gives a choice for
which the error in norm is at most $1/4$. Let $P$ be the union of
the blocks set aside and $C$ the set of marked edges. For every
$f_1,f_2$, we then have
\[
 \frac34\mathcal D(f_1,f_2)
 \le \frac8\theta\energy_C(f_1)+8\energy_P^w(f_2)
 \le \frac54\mathcal D(f_1,f_2).
\]
Taking first $f_2=0$ and then $f_1=0$, and dividing by eight,
gives both inequalities in \eqref{reservation} for the same $P$
and $C$.
\end{proof}

\Needspace{16\baselineskip}
\pdfbookmark[1]{Acknowledgements and references}{refs}
\section*{Acknowledgements}
This research was supported by the NSFC under grant number~12401447.

GPT-6.3 developed the proof under the authors' guidance. On
21~December 2026, the authors posted an earlier version of this paper
on Hexagon~\cite{WY26}. Now that they fully understand the proof, the
authors are submitting the present version to arXiv. The authors take full
responsibility for the correctness of the paper and are continuing
to clarify the details of the proof and improve the exposition.


\begin{thebibliography}{99}
\normalsize
\setlength{\itemsep}{4pt plus 1pt}
\setlength{\parsep}{0pt}

\bibitem{AGH}
J.~Ai, G.~Gutin and Y.~Hao.
\newblock A linear bound for nested cycles without geometric crossings.
\newblock \href{https://arxiv.org/abs/2609.02234v2}{arXiv:2609.02234v2}, 2026.

\bibitem{Bollobas}
B.~Bollob\'as.
\newblock Nested cycles in graphs.
\newblock In \emph{Probl\`emes combinatoires et th\'eorie des graphes}
(Orsay, 1976), Colloq. Internat. CNRS 260, pp.~49--50, 1978.

\bibitem{Bownik}
M.~Bownik.
\newblock \href{https://doi.org/10.1112/plms.70235}{Selector form of Weaver's conjecture and frame sparsification}.
\newblock \emph{Proc. Lond. Math. Soc.}, 133(5):e70235, 2026.
Numbering as in \href{https://arxiv.org/pdf/2405.18235v2\#page=28}{arXiv:2405.18235v2}, pp.~28--29.

\bibitem{BMMP}
C.~Bowtell, R.~Montgomery, A.~M{\"u}yesser, and A.~Pokrovskiy.
\newblock A proof of {Andersen}'s rainbow path conjecture for large {$n$}.
\newblock \href{https://arxiv.org/abs/2608.06369}{arXiv:2608.06369}, 2026.

\bibitem{BJ}
D.~Brada{\v c} and O.~Janzer.
\newblock {Hamiltonicity} of regular sublinear expanders.
\newblock \href{https://arxiv.org/abs/2605.15043}{arXiv:2605.15043}, 2026.

\bibitem{cycles}
D.~Chakraborti, O.~Janzer, A.~Methuku, and R.~Montgomery.
\newblock \href{https://doi.org/10.1016/j.aim.2025.110228}{%
  Edge-disjoint cycles with the same vertex set}.
\newblock \emph{Adv. Math.}, 469:110228, 2025.
\newblock Numbering as in \href{https://arxiv.org/abs/2404.07190}{arXiv:2404.07190} (2024).

\bibitem{reg}
D.~Chakraborti, O.~Janzer, A.~Methuku, and R.~Montgomery.
\newblock \href{https://doi.org/10.1090/tran/9694}{Regular subgraphs at every density}.
\newblock \emph{Trans. Amer. Math. Soc.}, 2026.
  Numbering as in
  \href{https://arxiv.org/abs/2411.11785v2}{arXiv:2411.11785v2}.

\bibitem{CES}
G.~Chen, P.~Erd\H{o}s and W.~Staton.
\newblock \href{https://doi.org/10.1006/jctb.1996.0005}{Proof of a conjecture of Bollob\'as on nested cycles}.
\newblock \emph{J. Combin. Theory Ser. B}, 66(1):38--43, 1996.

\bibitem{Cheeger}
F.~R.~K. Chung.
\newblock \emph{Spectral Graph Theory}, CBMS Reg. Conf. Ser. Math.~92, AMS, 1997.

\bibitem{Erdos}
P.~Erd{\H{o}}s.
\newblock \href{https://users.renyi.hu/~p_erdos/1976-36.pdf}{%
  Problems and results in graph theory and combinatorial analysis}.
\newblock In \emph{Proc. Fifth British Combinatorial Conference} (Aberdeen, 1975),
  \emph{Congr. Numer.} 15:169--192, 1976.

\bibitem{FKKL}
I.~Gil Fern\'andez, J.~Kim, Y.~Kim and H.~Liu.
\newblock \href{https://doi.org/10.1090/bproc/107}{Nested cycles with no geometric crossings}.
\newblock \emph{Proc. Amer. Math. Soc. Ser. B}, 9:22--32, 2022.

\bibitem{GFL}
I.~Gil Fern\'andez and H.~Liu.
\newblock \href{https://arxiv.org/abs/2201.07777}{How to build a pillar: A proof of Thomassen's conjecture}.
\newblock \emph{J. Combin. Theory Ser. B}, 162:13--33, 2023.

\bibitem{GJ}
B.~Granet and F.~Joos.
\newblock \href{https://doi.org/10.1002/rsa.21172}{%
  Random perfect matchings in regular graphs}.
\newblock \emph{Random Structures Algorithms}, 64(1):3--14, 2024.
Numbering as in \href{https://arxiv.org/abs/2301.10131}{arXiv:2301.10131}.

\bibitem{HIK}
D.~G. Harris, F.~Iliopoulos and V.~Kolmogorov.
\newblock \href{https://doi.org/10.4086/toc.2025.v021a005}{A new notion of
commutativity for the algorithmic Lov\'asz local lemma}.
\emph{Theory Comput.}, 21(5):1--34, 2025.

\bibitem{HMMP}
J.~Hyde, N.~Morrison, A.~M\"uyesser and M.~Pavez-Sign\'e.
\newblock \href{https://doi.org/10.1090/proc/17139}{Spanning trees in pseudorandom graphs via sorting networks}.
\newblock \emph{Proc. Amer. Math. Soc.}, 153:2353--2367, 2025.
Numbering as in \href{https://arxiv.org/abs/2311.03185}{arXiv:2311.03185}.

\bibitem{Janzer}
O.~Janzer.
\newblock \href{https://arxiv.org/abs/2006.01062}{Rainbow Tur\'an number of even cycles, repeated patterns and blow-ups of cycles}.
\newblock \emph{Israel J. Math.}, 253(2):813--840, 2023.

\bibitem{JS}
O.~Janzer and B.~Sudakov.
\newblock \href{https://doi.org/10.1017/fmp.2023.19}{Resolution of the
Erd\H{o}s--Sauer problem on regular subgraphs}.
\newblock \emph{Forum Math. Pi}, 11:e19, 2023.

\bibitem{Kim}
J.~Kim.
\newblock Ackermann hidden in the chords of cycles.
\newblock \href{https://arxiv.org/abs/2612.43242}{arXiv:2612.43242}, 2026.

\bibitem{KST}
T.~K\H{o}v\'ari, V.~T.~S\'os and P.~Tur\'an.
\newblock \href{https://doi.org/10.4064/cm-3-1-50-57}{On a problem of K.~Zarankiewicz}.
\newblock \emph{Colloq. Math.}, 3:50--57, 1954.

\bibitem{PRS}
L.~Pyber, V.~R\"odl and E.~Szemer\'edi.
\newblock \href{https://doi.org/10.1006/jctb.1995.1004}{Dense graphs without $3$-regular subgraphs}.
\newblock \emph{J. Combin. Theory Ser. B}, 63(1):41--54, 1995.

\bibitem{flow}
A.~Schrijver.
\newblock \emph{Combinatorial Optimization: Polyhedra and Efficiency}.
\newblock Springer, 2003.

\bibitem{Wang}
X.~Wang.
\newblock Cycles with many chords: An inverse Ackermann bound.
\newblock \href{https://arxiv.org/abs/2612.28629}{arXiv:2612.28629}, 2026.

\bibitem{WY26}
X.~Wang and G.~Yu.
\newblock A solution to Erd\H{o}s's problem on edge-disjoint cycles.
\newblock \href{https://hexagonmath.org/2612.05410v1}{Hexagon:2612.05410v1}, 2026.

\end{thebibliography}
\end{document}